\documentclass[11pt, reqno]{amsart}
\usepackage[a4paper,margin=1in]{geometry}
\usepackage[T1]{fontenc}
\usepackage[utf8]{inputenc}
\usepackage{lmodern}
\usepackage{microtype}
\usepackage{amsmath,amssymb,amsthm,mathtools,bm}
\usepackage{enumitem}
\usepackage[hidelinks]{hyperref}
\hypersetup{
  pdftitle={Blow-Up and Convergence for Nonlocal Hellinger--Kantorovich Flows},
  pdfauthor={Geuntaek Seo},
  pdfsubject={Localized minimizing movements and long-time behavior},
  pdfkeywords={Hellinger--Kantorovich, nonlocal interaction, minimizing movements, blow-up}
}
\usepackage{aliascnt}
\usepackage[capitalise]{cleveref}
\usepackage{mathrsfs}

\numberwithin{equation}{section}

\newtheorem{theorem}{Theorem}[section]

\newaliascnt{proposition}{theorem}
\newtheorem{proposition}[proposition]{Proposition}
\aliascntresetthe{proposition}

\newaliascnt{lemma}{theorem}
\newtheorem{lemma}[lemma]{Lemma}
\aliascntresetthe{lemma}

\newaliascnt{corollary}{theorem}
\newtheorem{corollary}[corollary]{Corollary}
\aliascntresetthe{corollary}

\theoremstyle{definition}
\newaliascnt{remark}{theorem}
\newtheorem{remark}[remark]{Remark}
\aliascntresetthe{remark}
\theoremstyle{plain}

\newaliascnt{definition}{theorem}

\aliascntresetthe{definition}

\newaliascnt{assumption}{theorem}

\aliascntresetthe{assumption}

\theoremstyle{remark}
\newtheorem*{remark*}{Remark}
\theoremstyle{plain}

\crefname{theorem}{Theorem}{Theorems}
\crefname{proposition}{Proposition}{Propositions}
\crefname{lemma}{Lemma}{Lemmas}
\crefname{corollary}{Corollary}{Corollaries}
\crefname{remark}{Remark}{Remarks}
\crefname{definition}{Definition}{Definitions}
\crefname{assumption}{Assumption}{Assumptions}

\newcommand{\T}{\mathbb T}
\newcommand{\R}{\mathbb R}

\newcommand{\F}{\mathcal F}
\newcommand{\Ocl}{\overline{\Omega}}
\newcommand{\Diss}{\mathcal D}
\newcommand{\HK}{\mathsf{H\kern-3pt K}}
\newcommand{\Kstar}{\mathbb K_*}
\newcommand{\Hstar}{\mathcal H_*}
\newcommand{\ip}[2]{(#1,#2)_*}

\newcommand{\dd}{\mathrm{d}}
\newcommand{\diver}{\operatorname{div}}

\newcommand{\Ker}{\operatorname{Ker}}

\newcommand{\divN}{\operatorname{div}_{N}}
\newcommand{\BL}{\mathrm{BL}^*}
\newcommand{\G}{\mathcal G}
\newcommand{\Wreg}{W_{\mathrm r}}
\newcommand{\esssup}{\operatorname*{ess\,sup}}
\DeclareMathOperator*{\argmin}{arg\,min}

\title[Blow-up and convergence for nonlocal $\HK$ flows]{
Blow-Up and Convergence for\\
Nonlocal Hellinger--Kantorovich Flows}
\author{Geuntaek Seo}
\address{Department of Mathematics, Pohang University of Science and Technology,
Pohang 37673, Republic of Korea}
\email{gtseo@postech.ac.kr}
\date{}

\begin{document}
\begin{abstract}
We study the Hellinger--Kantorovich (\(\HK\)) gradient flow of the
Boltzmann entropy with confinement and nonlocal interactions on smooth
bounded domains and flat tori. The interaction kernel may change sign
and may include a repulsive Green term.
We establish a sharp dichotomy between finite-time blow-up and
convergence to equilibrium. The mass blows up in finite time if and
only if the energy lies below a kernel-independent threshold at some
time. Near the blow-up time \(T\), mass and energy are asymptotic to
\(\Lambda/(T-t)\) and \(-\Lambda/[2(T-t)^2]\), respectively, for some
\(\Lambda>0\). Every global solution with positive initial mass
has finite \(\HK\)-length and converges to a single positive equilibrium.
We construct the flow by a mass-constrained minimizing movement scheme.
Copositivity of the kernel characterizes both solvability of every
unrestricted step and global existence for all bounded nonnegative initial data.
A \L{}ojasiewicz--Simon inequality involving only the reaction
dissipation yields convergence rates.
If a positive equilibrium attains the energy threshold, it is
the unique positive equilibrium and has optimal exponent \(2/3\).
The resulting \(O(t^{-1})\) convergence rate in \(\HK\) is sharp.
\end{abstract}
\maketitle

\section{Introduction}

Finite-time blow-up and convergence to equilibrium can both occur in
nonlocal Hellinger--Kantorovich (\(\HK\)) gradient flows.
In this paper, we establish a dichotomy between these two behaviors
for a class of such flows and identify a sharp energy threshold.  
If the energy lies strictly below this threshold at some time, the
total mass blows up in finite time. Otherwise the solution exists
globally and converges to a single positive equilibrium.

In \(\HK\) gradient flows, the first variation \(\xi\) of the energy
determines both the transport velocity \(-\nabla\xi\) and the reaction
rate \(-\xi\) per unit mass. This coupling occurs in fitness-driven
population models \cite{KMV16b} (see also \cite{CCL10} for related
dispersal models). Birth--death dynamics arise in optimization and
sampling \cite{RJBV19,LuLuNolen19,Chizat22,LMSz23}. The \(\HK\)
distance is also called Wasserstein--Fisher--Rao
\cite{CPSV18,KMV16,LMS16,LMS18}.

Let \(\Omega\) be a smooth bounded connected domain in \(\R^n\) or the
flat torus \(\T^n=\R^n/\mathbb Z^n\). On the torus write \(\Ocl=\Omega\).
For a confinement potential \(V\) and a symmetric kernel \(W\), set
\begin{equation}\label{eq:intro-energy}
  \F(\rho)=\int_\Omega(\rho\log\rho-\rho+1)\,\dd x
       +\int_\Omega V\rho\,\dd x
       +\frac12\int_\Omega\rho W[\rho]\,\dd x,
\end{equation}
with interaction potential
\(W[g](x)=\int_\Omega W(x,y)g(y)\,\dd y.
\)
With the normalization \(\HK=\HK_{1,1}\), the gradient flow of \(\F\)
takes the form
\begin{gather}
  \partial_t\rho=\diver(\rho\nabla\xi_\rho)-\rho\xi_\rho,
  \qquad \rho(0)=\rho_0,\label{eq:intro-flow}\\
  \rho\partial_\nu\xi_\rho
   =\partial_\nu\rho+\rho\partial_\nu(V+W[\rho])=0
   \qquad\text{on }\partial\Omega,\label{eq:intro-no-flux}
\end{gather}
where the first variation at a positive density is
\[
\xi_\rho:=\delta\F/\delta\rho=\log\rho+V+W[\rho].
\]
For nonnegative densities we use
\(\rho\nabla\xi_\rho=\nabla\rho+\rho\nabla(V+W[\rho])\) and
\(\rho\xi_\rho=\rho\log\rho+\rho(V+W[\rho])\).
On the torus the boundary condition is replaced by periodicity.
Mass is free to vary in this \emph{conic} flow. Its spherical
counterpart preserves mass \cite{KV19,LaschosMielke19}.

Let \(\G\) be the mean-zero Neumann or periodic Green kernel
of \(-\Delta\), so that
\[
 -\Delta\G[g]=g-\frac{1}{|\Omega|}\int_\Omega g\,\dd x,
 \qquad \int_\Omega\G[g]\,\dd x=0 .
\]
We consider
\begin{equation}\label{eq:kernel-splitting}
  W=W_{\mathrm r}+\chi\mathcal G,\qquad \chi\geq0,
\end{equation}
where \(W_{\mathrm r}\) may have either sign. For some \(0<\alpha<1\)
we assume
\begin{equation}\label{eq:regular-assumptions}
  V\in C^{2,\alpha}(\Ocl),\qquad
  W_{\mathrm r}\in C^{2,\alpha}(\Ocl\times\Ocl),\qquad
  W_{\mathrm r}(x,y)=W_{\mathrm r}(y,x).
\end{equation}
Let \(\mathcal M_+(\Ocl)\) denote the space of finite nonnegative
Borel measures on \(\Ocl\) and set \(m(\mu)=\mu(\Ocl)\). We identify
a density \(\rho\) with the measure \(\rho\,\dd x\) and call it
\emph{admissible} if \(0\leq\rho\in L^\infty(\Omega)\) and
\(m(\rho)>0\). We set \(\F(\mu)=+\infty\) 
unless \(\mu\) has a density for which \eqref{eq:intro-energy} is finite.

We write \(f_-=\max\{-f,0\}\). Since \(W_-\) is bounded, the quadratic form
\[
  Q_W(g):=\iint_{\Omega\times\Omega}W(x,y)g(x)g(y)\,\dd x\,\dd y
  \in(-\infty,\infty]\qquad(0\leq g\in L^1(\Omega))
\]
is well defined. The kernel \(W\) is \emph{copositive} if \(Q_W(g)\geq0\)
for every such \(g\).

A simple example shows that the initial energy alone need not determine
the outcome. Take \(V=0\) and \(W\equiv-a\) with \(0<a|\Omega|<e^{-1}\).
For spatially uniform densities \(\rho(t,x)=m(t)/|\Omega|\), write
\(E(m)=\F(m/|\Omega|)\). The equation reduces to
\[
 m'=-mE'(m)=m\bigl(am-\log(m/|\Omega|)\bigr).
\]
There are two positive stationary masses \(m_1<1/a<m_2\). If
\(0<m(0)<m_2\) then \(m(t)\to m_1\), while \(m(0)>m_2\) leads to
finite-time blow-up since \(m'\sim am^2\) as \(m\to\infty\).
The energy \(E\) has a strict local maximum at \(m_2\). We can
therefore choose two initial masses, one in \((m_1,m_2)\) and one
above \(m_2\), with the same energy and different outcomes.

A difficulty arises when we try to construct the flow by minimizing movements.
Given \(\mu\in\mathcal M_+(\Ocl)\) and a time step \(\tau>0\), the
Jordan--Kinderlehrer--Otto (JKO) scheme \cite{JKO98} calls for minimizing
\[
 \Phi_\tau(w\mid\mu):=\F(w)+\frac{\HK^2(w,\mu)}{2\tau},
 \qquad w\in\mathcal M_+(\Ocl).
\]
In the example above, this functional has infimum \(-\infty\) even
when \(\mu\) is one of the two equilibria. More generally, whenever
copositivity fails, truncation gives a bounded \(g\geq0\) with \(Q_W(g)<0\).
Since \(\HK^2(\lambda g,\mu)\) grows at most linearly in \(\lambda\),
\[
 \lim_{\lambda\to\infty}\frac{\Phi_\tau(\lambda g\mid\mu)}{\lambda^2}
 =\frac12 Q_W(g)<0 .
\]
We therefore minimize \(\Phi_\tau(\cdot\mid\mu)\) on the mass ball
\[
 \mathcal S_\tau:=\{w\in\mathcal M_+(\Ocl):m(w)\leq L_\tau\}.
\]
Since \(\HK(w,0)=2\sqrt{m(w)}\), this is the closed \(\HK\) ball
of radius \(2\sqrt{L_\tau}\) about zero. We choose \(L_\tau>0\)
so that \(L_\tau\to\infty\) and \(\tau L_\tau\to0\) as \(\tau\downarrow0\),
for instance \(L_\tau=\tau^{-1/2}\). With \(\rho^0=\rho_0\), define
\begin{equation}\label{eq:jko}
  \rho^i\in\argmin_{w\in\mathcal S_\tau}
  \Phi_\tau(w\mid\rho^{i-1})\quad(i\geq1),\qquad
  \rho_\tau(t)=\rho^{\lceil t/\tau\rceil}\quad(t\geq0).
\end{equation}

\begin{theorem}[Localized minimizing movements]\label{thm:jko}
Assume \eqref{eq:kernel-splitting}--\eqref{eq:regular-assumptions}
and let \(\rho_0\) be admissible.
\begin{enumerate}[label=\textup{(\roman*)},itemsep=5pt]
\item \textup{Existence and uniqueness.}
There exists a unique maximal nonnegative solution \(\rho\) of
\eqref{eq:intro-flow}--\eqref{eq:intro-no-flux} such that
\(\rho\in\nobreak C([0,T_{\max});L^1(\Omega))\) and \(\rho\) is classical for \(t>0\).
For every \(0<S<T_{\max}\),
\(\rho\in C([0,S];L^2(\Omega))\cap L^\infty((0,S)\times\Omega)\).
It is strictly positive and of class \(C^{2+\alpha,1+\alpha/2}\)
on \(\Ocl\times[s,S]\) for \(0<s<S<T_{\max}\). The maximal time satisfies
\begin{equation}\label{eq:existence-time}
  T_{\max}\geq\frac{1}{8C_0(1+m(\rho_0))},\qquad
  C_0=\frac{|\Omega|}{e}+\|V_-\|_\infty+\|W_-\|_\infty .
\end{equation}

\item \textup{Metric gradient flow.}
On each \([0,S]\) with \(0<S<T_{\max}\), \(\rho\) is a curve of
maximal slope for \(\F\) with respect to its descending \(\HK\) slope.
It is absolutely continuous in \(\HK\) with square-integrable speed and satisfies
\begin{equation}\label{eq:metric-ede}
 \F(\rho(t))
 +\frac12\int_s^t|\dot\rho(r)|_{\HK}^2\,\dd r
 +\frac12\int_s^t|\partial\F|_{\HK}^2(\rho(r))\,\dd r
 =\F(\rho(s))
\end{equation}
for all \(0\leq s\leq t\leq S\).

\item \textup{Convergence of the scheme.}
Each step of \eqref{eq:jko} admits a minimizer for every \(\tau>0\).
Fix \(0<S<T_{\max}\) and set \(N_\tau=\lceil S/\tau\rceil\).
There exists \(\tau_S>0\) such that for \(0<\tau<\tau_S\) every
sequence of minimizers satisfies \(m(\rho^i)<L_\tau\) for \(1\leq i\leq N_\tau\).
As \(\tau\downarrow0\), uniformly over all such choices,
\begin{gather}
 \sup_{0\leq t\leq S}\bigl(\HK(\rho_\tau(t),\rho(t))+\|\rho_\tau(t)-\rho(t)\|_{L^1}
       +|\F(\rho_\tau(t))-\F(\rho(t))|\bigr)\longrightarrow0,
       \label{eq:jko-conv}\\
 \sum_{i=1}^{N_\tau}\frac{\HK^2(\rho^i,\rho^{i-1})}{\tau}
 \longrightarrow\int_0^S|\dot\rho(t)|_{\HK}^2\,\dd t
 =\F(\rho_0)-\F(\rho(S)).\label{eq:jko-action}
\end{gather}
\end{enumerate}
If \(W\) is copositive, \textup{(iii)} also holds for unrestricted minimization.
\end{theorem}

The balance law for \(m(t)=m(\rho(t))\) gives a sharp blow-up
threshold independent of \(W\).

\begin{theorem}[Finite-time blow-up or global convergence]
\label{thm:intro-main}
Let \(\rho\) be the solution of \cref{thm:jko} and set
\begin{equation}\label{eq:intro-blowup-threshold}
  B_V:=|\Omega|-\frac12\int_\Omega e^{1-V(x)}\,\dd x .
\end{equation}
\begin{enumerate}[label=\textup{(\roman*)}]
\item The maximal time \(T_{\max}\) is finite if and only if
\(\F(\rho(t))<B_V\) for some \(0\leq t<T_{\max}\), where
\(\F(\rho(0))=\F(\rho_0)\).
In this case, writing \(T=T_{\max}\), there is \(\Lambda>0\) such that
\[
  m(t)\sim\frac{\Lambda}{T-t},\qquad
  \F(\rho(t))\sim-\frac{\Lambda}{2(T-t)^2}
  \qquad(t\uparrow T).
\]
\item If \(T_{\max}=\infty\), the trajectory is uniformly bounded in
\(L^\infty\) and has finite \(\HK\)-length. It converges in \(\HK\) and
in \(C^{2,\alpha}(\Ocl)\) to a positive stationary density \(\rho_*\)
with \(\xi_{\rho_*}=0\).
\end{enumerate}
\end{theorem}

For the two solutions of equal initial energy in the opening example,
the one with smaller initial mass is global and its energy decreases
strictly. By \textup{(i)} their common initial energy must therefore
exceed \(B_V\). Only the solution with larger initial mass crosses
below \(B_V\). The criterion also identifies the kernels for which
all admissible data give global solutions.

\begin{corollary}[Copositivity]\label{cor:intro-copositive}
Under the assumptions on \(V,W\) in \cref{thm:jko}, the following
are equivalent.
\begin{enumerate}[label=\textup{(\roman*)}]
\item \(W\) is copositive.
\item For every \(\tau>0\) and \(\mu\in\mathcal M_+(\Ocl)\),
\[
 \argmin_{w\in\mathcal M_+(\Ocl)}\Phi_\tau(w\mid\mu)\ne\varnothing .
\]
\item Every admissible initial density generates a global solution.
\end{enumerate}
If copositivity fails, \(\Phi_\tau(\cdot\mid\mu)\) is unbounded below
for every \(\tau>0\) and \(\mu\in\mathcal M_+(\Ocl)\). There are then
admissible initial densities of arbitrarily negative energy whose
solutions blow up in finite time.
\end{corollary}

\begin{proof}
If \(W\) is copositive, pointwise minimization of the local part gives
\[
 \F(\rho)\geq|\Omega|-\int_\Omega e^{-V}\,\dd x>B_V.
\]
Hence every admissible initial density generates a global solution by
\cref{thm:intro-main}\textup{(i)}.

Conversely, if copositivity fails, then \(\F(\lambda g)\to-\infty\)
along the same ray that makes the unrestricted JKO functional unbounded
below. By \cref{thm:intro-main}\textup{(i)}, the solution starting from
\(\lambda g\) blows up in finite time for all sufficiently large \(\lambda\).
This proves the equivalence of \textup{(i)} and \textup{(iii)}.
The assertions concerning unrestricted minimization follow from
\cref{lem:unrestricted}.
\end{proof}

For \(g\in L^2\), testing the Green equation by \(\G[g]\) gives
\(Q_{\G}(g)=\int_\Omega|\nabla\G[g]|^2\,\dd x\geq0\). By truncation,
\(W=\chi\G-a\) satisfies \(Q_W(g)\geq-a\,m(g)^2\) for all
\(0\leq g\in L^1\), with equality for constants. Thus \(W\) fails
to be copositive for every \(a>0\). If \(0<a\int_\Omega e^{1-V}\,\dd x\leq1\),
\cref{sec:mass-criterion} gives an initial mass bound that ensures
global existence and keeps the constraint inactive at every step for
\(0<\tau<\tau_0\), with \(\tau_0\) independent of the time horizon.
For \(V=0\) this bound is sharp.

\emph{The discrete mass balance.}
The proofs of \cref{thm:jko,thm:intro-main} use the same radial
variation \(w\mapsto rw\), whether or not \(W\) is copositive.
For a density \(w\) of finite energy, the interaction energy of
\(rw\) is quadratic in \(r\) and therefore cancels in
\begin{equation}\label{eq:J}
  J(w):=\F(w)-\frac12\left.\frac{\dd}{\dd r}\F(rw)\right|_{r=1}
  =|\Omega|+\frac12\int_\Omega w(\log w+V-2)\,\dd x.
\end{equation}
The last expression defines \(J\) for every density of finite entropy.

To see how the mass constraint becomes inactive, write
\(m_i=m(\rho^i)\) and \(d_i=\HK(\rho^i,\rho^{i-1})\).
Since \(r\rho^i\in\mathcal S_\tau\) for \(0<r\leq1\), the left derivative
of the objective in \eqref{eq:jko} at \(r=1\) gives
\begin{equation}\label{eq:discrete-mass}
  m_i-m_{i-1}+\tfrac14d_i^2\leq 2\tau\bigl(J(\rho^i)-\F(\rho^i)\bigr),
\end{equation}
with equality whenever \(m_i<L_\tau\).
In particular,
\(m_i-m_{i-1}\leq C_0\tau(1+m_i)^2\). This estimate alone allows a jump
from bounded mass to mass of order \(\tau^{-1}\) in one step.
The condition \(\tau L_\tau\to0\) rules out such jumps. For small
\(\tau\) we obtain \(m_i<L_\tau\) up to the time on the right of
\eqref{eq:existence-time}. The entropy-transport optimality conditions
then identify \(d_i^2/\tau^2\) with the full dissipation at \(\rho^i\), yielding
compactness for the passage to the weak equation.
Convergence of the discrete masses at each restart lets us iterate
the local estimate up to any fixed \(S<T_{\max}\) (\cref{sec:recovery}).

\emph{Mass control and blow-up.}
On \([0,S]\), the sum of the corrections \(d_i^2/4\) in
\eqref{eq:discrete-mass} tends to zero by
\eqref{eq:jko-action}. In continuous time, testing
\eqref{eq:intro-flow} with \(1\) for \(t>0\) gives
\[
 m'=-\int_\Omega \rho\,\xi_\rho\,\dd x
    =-\left.\frac{\dd}{\dd r}\F(r\rho)\right|_{r=1}.
\]
By \eqref{eq:J}, this is equivalent to the continuous mass balance
\(\F(\rho)+\tfrac12 m'=J(\rho)\). Minimizing pointwise, we find
that \(J\) attains its minimum \(B_V\) in \eqref{eq:intro-blowup-threshold}
only at \(e^{1-V}\). Combining the mass balance with the energy
dissipation identity, we obtain
\[
 m'\geq 2(B_V-\F(\rho)),\qquad
 -\frac{\dd}{\dd t}\F(\rho)\geq
 \int_\Omega \rho\,\xi_\rho^2\,\dd x\geq\frac{(m')^2}{m}.
\]
The integral is the \emph{reaction dissipation}. The last step uses
Cauchy--Schwarz.

If the energy of a global solution reaches \(B_V\), it stays there by
monotonicity and \cref{thm:intro-main}\textup{(i)}. Then \(m'=0\)
and \(J(\rho)=B_V\), so \(\rho=e^{1-V}\) thereafter.

Once \(\F(\rho)<B_V\), the normalized deficit
\(R=(B_V-\F(\rho))/m^2\) is positive and nondecreasing, so
\(m'\geq2Rm^2\) forces finite-time blow-up. Conversely, the lower
bound \eqref{eq:existence-time} lets us restart the flow as long as
the mass stays bounded. For sufficiently large mass, the \(m\log m\)
lower bound on \(J\) and energy monotonicity give \(m'\geq m\), hence
\(-\frac{\dd}{\dd t}\F(\rho)\geq m'\). Thus unbounded mass forces
the energy to tend to \(-\infty\).

For fixed \(\Omega\) and \(V\), \(B_V\) is the largest threshold valid
for all these kernels. Once the energy lies below \(B_V\),
\eqref{eq:time-to-blowup} gives two-sided bounds on the time to
blow-up in terms of the mass and energy. The limit
\(R_\infty:=\lim_{t\uparrow T}R(t)\in(0,\infty)\) determines the
leading constant \(\Lambda=(2R_\infty)^{-1}\).
The decomposition of \(R'\) in \eqref{eq:deficit-derivative}
also shows that the accumulated \(\HK\)-length is asymptotic to
\(2\sqrt m\), while the length traveled by \(\rho/m\) as the mass
grows from \(M\) to \(AM\) tends to zero for each fixed \(A>1\)
as \(M\to\infty\) (\cref{cor:length-blowup,cor:normalized-length}).

\emph{Convergence to a single equilibrium.}
We now turn to global solutions. The mass bound from
\cref{prop:mass-energy-alternative} yields uniform positivity and
precompactness for \(t\geq t_0>0\) (\cref{cor:mass-compactness}).
The energy identity then gives a stationary limit along a subsequence.
A precompact dissipative
orbit can accumulate on a continuum of equilibria \cite{PR96},
and stationary branches occur in related McKean--Vlasov models
\cite{CGPS20}. To rule out such accumulation, we bound the remaining
\(\HK\)-length of the trajectory using a local \L{}ojasiewicz--Simon
inequality involving only the reaction dissipation.

Convergence of \(\HK\) gradient flows is known for local decreasing fitness
\cite{KV20} and fixed-reference entropies \cite{MZ25}.
The evolutionary variational inequality theory of
\cite{LaschosMielke26} uses geodesic semiconvexity. In conic
\(\HK\), radial geodesics preclude a global geodesic
\(\lambda\)-convexity bound even for Boltzmann entropy alone
\cite[Example~6.5]{LMS23}.

The Wasserstein flows in \cite{CCF26,MR24} conserve mass.
To prove a \L{}ojasiewicz inequality near equilibrium, Choi, Jeong,
and Seo~\cite{CJS25} use transport coordinates given by the
Wasserstein exponential map, while Choi and Seo~\cite[Appendix~B]{CS26}
use linearized transport coordinates of the form
\(\rho_\phi=\rho_*-\diver(\rho_*\nabla\phi)\).

For \(\HK\), we use the analogous affine chart
\[
  \rho_\phi=\rho_*+\mathbb K_{\rho_*}\phi,\qquad
  \mathbb K_\rho\phi=-\diver(\rho\nabla\phi)+\rho\phi.
\]
The reaction term makes the Onsager operator
\(\mathbb K_{\rho_*}\colon H^1\to(H^1)'\) invertible, allowing
changes of mass (see \S\ref{sec:chart}).
Pure reaction at rate \(\mathbb K_{\rho_*}\phi/\rho_*\) gives the same
variation. In the inner product on potentials induced by the
\(L^2(\rho_*\,\dd x)\) norm of this rate, the entropy Hessian is the
identity and the interaction Hessian is compact and self-adjoint.
We reduce the energy to the kernel of their sum and apply the
finite-dimensional \L{}ojasiewicz inequality to obtain, for
\(\|\rho/\rho_*-1\|_\infty\) small,
\[
 \left(\int_\Omega \rho\,\xi_\rho^2\,\dd x\right)^{1/2}
 \geq c\,|\F(\rho)-\F(\rho_*)|^\theta,\qquad \tfrac12\leq\theta<1.
\]
See \cite{Simon83,Chill03,FeehanMaridakis20} for the analytic framework
and \cite{FIP04,FLP07,GG14,Griepentrog14} for related reductions in
nonlocal problems.

The inequality holds for bounded \(V\) and symmetric kernels with
uniformly integrable rows, including locally integrable Riesz and
logarithmic singularities of either sign.
The exponent \(1/2\) is admissible exactly at Morse--Bott equilibria
(\cref{thm:intro-local}\textup{(ii)}). For the kernels of \cref{thm:jko}, the
reaction and full dissipation inequalities admit the same exponents
and give exponential or algebraic convergence in \(\HK\).
If a positive equilibrium has energy \(B_V\), its optimal exponent
is \(2/3\). Every global solution of \cref{thm:jko} then converges to it
in \(\HK\) at rate
\(O(t^{-1})\), attained for \(\rho_0=c e^{1-V}\), \(0<c<1\)
(\cref{prop:sharp-rate}).

\emph{Related variational constructions.}
Flei\ss ner \cite{Fleissner21} constructed direct \(\HK\) minimizing
movements for scalar reaction--diffusion equations with local
energies. For Keller--Segel, Carrillo and Santambrogio \cite{CS18}
imposed a pointwise density constraint in a Wasserstein scheme
and proved its inactivity for short times. Here a single bound
on the mass suffices up to any time strictly before \(T_{\max}\).

For a fully implicit \(\HK\) step, Seo, Kim, Son and Hwang
\cite[Theorem~2.6]{SKSH26} derived a discrete Euler equation and
an exact dissipation identity via optimal maps, in a different
normalization. They assume coercivity of the step functional,
upper and positive lower bounds on the previous density, a continuous
interaction kernel and a compact convex domain or flat torus.
In \cref{prop:discrete} we derive the identity directly from an
optimal plan. This allows vacuum in the previous
density, a repulsive Green singularity and intrinsic transport
in nonconvex domains. A consistency estimate with error quadratic
in the step distance gives the weak no-flux equation in the limit.

Transport--reaction splitting has been used for nonlocal equations
\cite{GM17,GLM19} and for Keller--Segel equations with a logistic
source \cite{KKS26}. A uniform lower bound on the reaction potential,
as in \cite{GLM19}, rules out the quadratic growth \(m'\geq c m^2\)
with \(c>0\) that drives blow-up here.
For other energy methods in parabolic blow-up problems, see
\cite{Levine73,QS19}.

\emph{Organization.}
After the metric preliminaries in \cref{sec:setting},
\cref{sec:parabolic} proves \cref{thm:jko}.
\Cref{sec:global} gives the blow-up criterion, the asymptotics at
blow-up and a mass criterion for global existence.
\Cref{sec:LS} proves convergence and gives the sharp rate at the
critical equilibrium.
Readers interested primarily in the dynamics can proceed directly to
these sections after \cref{thm:jko} and the estimates in
\cref{sec:continuation}.

\section{Setting and Hellinger--Kantorovich calculus}\label{sec:setting}

We use volume measure \(\dd x\), set \(0\log0=0\) and take \(d\) to
be the intrinsic length distance on \(\Ocl\) or the flat distance on
the torus. With unit transport and reaction weights our normalization
is \(\HK_{1,1}(\Ocl,d)=2\HK_{1,4}(\Ocl,d/2)\) \cite{LMS16,LMS18}.

\subsection{Entropy-transport and radial scaling}\label{sec:LET}
The distance \(\HK\) metrizes narrow convergence on
\(\mathcal M_+(\Ocl)\) \cite[Theorem~7.15]{LMS18}. Set
\[
 H(r)=r\log r-r+1,\qquad
 c(x,y)=\cos^2\!\left(\tfrac12\min\{d(x,y),\pi\}\right).
\]
For \(\nu,\mu\in\mathcal M_+(\Ocl)\), we write \(\gamma_1=a\nu\) and
\(\gamma_2=b\mu\) for the marginals of a plan \(\gamma\) on \(\Ocl^2\).
The cost is infinite if either density fails to exist.

By the logarithmic entropy-transport formula
\cite[Theorems~6.2, 6.3 and~7.20]{LMS18},
\begin{equation}\label{eq:LET}
 \frac14\HK^2(\nu,\mu)=\min_{\gamma\geq0}\mathcal C_{\nu,\mu}(\gamma),
 \qquad
 \mathcal C_{\nu,\mu}(\gamma)=
 \int H(a)\,\dd\nu+\int H(b)\,\dd\mu-\int\log c\,\dd\gamma .
\end{equation}
The entropy terms penalize deviations of the marginals from \(\nu\)
and \(\mu\), while \(-\log c\) is the transport cost per unit mass,
with \(-\log0=+\infty\). The zero plan gives
\(\HK^2(\nu,\mu)\leq4(m(\nu)+m(\mu))\), with equality if \(\mu=0\).
Every optimizer satisfies
\begin{equation}\label{eq:contact}
 a(x)b(y)\geq c(x,y)\quad(\nu\otimes\mu)\text{-a.e.},\qquad
 a(x)b(y)=c(x,y)>0\quad\gamma\text{-a.e.}
\end{equation}
Indeed, finite cost gives integrability of the three logarithms
against \(\gamma\). For any bounded \(f\),
\[
 0=\left.\frac{\dd}{\dd\varepsilon}
       \mathcal C_{\nu,\mu}((1+\varepsilon f)\gamma)\right|_{\varepsilon=0}
   =\int f(x,y)\log\frac{a(x)b(y)}{c(x,y)}\,\dd\gamma(x,y).
\]
This gives equality on the plan. To include points where a marginal
density vanishes, take \(E\) with \(a,b\) bounded above and \(c\)
bounded away from zero. Adding \(\varepsilon\eta\) with
\(\eta=\mathbf1_E(\nu\otimes\mu)\) gives
\[
 0\leq\left.\frac{\dd}{\dd\varepsilon}
       \mathcal C_{\nu,\mu}(\gamma+\varepsilon\eta)
       \right|_{\varepsilon=0+}
   =\int_E\log\frac{a(x)b(y)}{c(x,y)}\,\dd(\nu\otimes\mu)(x,y).
\]
The added marginal densities are bounded, so the convex difference
quotients decrease to the derivative with an integrable upper bound.
A violation of \eqref{eq:contact} on a set of positive product measure
would give such an \(E\) with negative integral, possibly \(-\infty\).

For an optimal plan \(\gamma\) of mass \(|\gamma|\), \eqref{eq:contact}
gives \(\HK^2(\nu,\mu)/4=m(\nu)+m(\mu)-2|\gamma|\).
Under \((\nu,\mu,\gamma)\mapsto(r\nu,\mu,\sqrt r\,\gamma)\),
the marginal densities become \(a/\sqrt r,\sqrt r\,b\). The
logarithmic shifts cancel, so for any finite-cost plan \(\eta\)
and \(r>0\),
\[
 \mathcal C_{r\nu,\mu}(\sqrt r\,\eta)-rm(\nu)-m(\mu)
  =\sqrt r\,\bigl(\mathcal C_{\nu,\mu}(\eta)-m(\nu)-m(\mu)\bigr).
\]
Thus \(\sqrt r\,\gamma\) is optimal for \((r\nu,\mu)\), giving the
cone scaling law \cite{LaschosMielke19}
\begin{equation}\label{eq:cone}
 \HK^2(r\nu,\mu)=4\bigl(rm(\nu)+m(\mu)-2\sqrt r\,|\gamma|\bigr).
\end{equation}

\subsection{Action, dissipation and metric speed}\label{sec:action}
Suppose a narrowly continuous density curve satisfies
\(\partial_t\rho+\diver(\rho v)=\zeta\rho\) weakly on \(\Ocl\),
including the no-flux condition. For finite action and \(s<t\),
\begin{equation}\label{eq:metric-speed-upper}
  \HK(\rho(s),\rho(t))^2
  \leq(t-s)\int_s^t\int_\Omega (|v(r)|^2+\zeta(r)^2)\rho(r)\,\dd x\,\dd r.
\end{equation}
On the unit interval the length-space duality theorem
\cite[Theorem~8.12(ii)]{LMS18}, with base distance \(d/2\) and test
functions rescaled by a factor of four, gives
\begin{equation}\label{eq:dual}
 \tfrac12\HK^2(\mu_0,\mu_1)
 =\sup_\phi\left(\int\phi(1,\cdot)\,\dd\mu_1-\int\phi(0,\cdot)\,\dd\mu_0\right).
\end{equation}
The tests \(\phi=\phi(\sigma,x)\) are \(C^1\) in time with values in
the Lipschitz functions on \(\Ocl\) and satisfy
\(\partial_\sigma\phi+\tfrac12|D_d\phi|^2+\tfrac12\phi^2\leq0\),
where \(|D_d\phi|\) denotes the local slope for \(d\). This slope
agrees almost everywhere in the interior with \(|\nabla\phi|\).
For \(C^1\) functions it is bounded by \(|\nabla\phi|\) also at the
boundary, by integration along short paths.

To test the continuity equation on the unit interval, note that
\(\rho v,\rho\zeta\in L^1\) by finite action and bounded mass.
The intrinsic and Euclidean distances are locally comparable in
smooth boundary charts. Lipschitz extension and mollification in
space and time give smooth approximants converging uniformly with
uniformly bounded first derivatives converging almost everywhere.
Dominated convergence therefore permits the dual tests. Completing
squares gives \(\partial_\sigma\phi+v\cdot\nabla\phi+\zeta\phi
\leq\tfrac12(|v|^2+\zeta^2)\) a.e. Taking the supremum and rescaling
time yields \eqref{eq:metric-speed-upper}.

\emph{The gradient flow and its dissipation.}
For bounded \(\rho\), we define the Onsager operator
\(\mathbb K_\rho\colon H^1\to(H^1)'\) by
\[
  \langle\mathbb K_\rho\phi,\eta\rangle
   =\int_\Omega \rho(\nabla\phi\cdot\nabla\eta+\phi\eta)\,\dd x
   \qquad(\phi,\eta\in H^1).
\]
For positive classical solutions, the no-flux condition lets us write
\eqref{eq:intro-flow} as \(\partial_t\rho=-\mathbb K_\rho\xi_\rho\).
Testing by \(\xi_\rho\) gives
\begin{equation}\label{eq:EDI}
  \frac{\dd}{\dd t}\F(\rho(t))=-\Diss(\rho(t)),\qquad
  \Diss(\rho):=\int_\Omega\rho\bigl(|\nabla\xi_\rho|^2+\xi_\rho^2\bigr)\,\dd x.
\end{equation}
For bounded uniformly positive densities we set
\(\Diss(\rho)=+\infty\) if \(\xi_\rho\notin H^1\).

\emph{Metric speed.}
Along a positive classical solution the pair
\((-\nabla\xi_\rho,-\xi_\rho)\) has action \(\Diss(\rho)\),
locally bounded at positive times. Thus \eqref{eq:metric-speed-upper}
gives local Lipschitz continuity in \(\HK\) and
\begin{equation}\label{eq:weak-speed}
  |\dot\rho(t)|_{\HK}\leq\sqrt{\Diss(\rho(t))}
  \qquad\text{for almost every }t.
\end{equation}
We use the same dual test for the reverse of \eqref{eq:weak-speed}
and for the slope.
Fix \(\psi\in C^2(\Ocl)\) and put \(A=|\nabla\psi|^2+\psi^2\).
For small \(|\varepsilon|\),
\[
  \phi(\sigma)=\varepsilon\psi-\sigma\bigl(\tfrac12\varepsilon^2 A
                              +C|\varepsilon|^3\bigr)
\]
is admissible in \eqref{eq:dual} for large fixed \(C\). Indeed the
terms of order two cancel and \(\nabla A\) is bounded. Hence
\begin{equation}\label{eq:dual-test}
 \varepsilon\int\psi\,\dd(\mu_1-\mu_0)
 \leq\tfrac12\HK^2(\mu_0,\mu_1)+\tfrac12\varepsilon^2\int A\,\dd\mu_1
                           +C|\varepsilon|^3m(\mu_1).
\end{equation}
At \(t\in(0,T_{\max})\), take \(\psi=-\xi_{\rho(t)}\),
\(\mu_0=\rho(t)\) and \(\mu_1=\rho(t+\varepsilon)\). By \eqref{eq:EDI},
\[
 \lim_{\varepsilon\to0}
 \frac{1}{\varepsilon}\int\psi\,\dd(\mu_1-\mu_0)
 =\int_\Omega\psi\,\partial_t\rho(t)\,\dd x
 =\Diss(\rho(t))=\int A\,\dd\mu_0 .
\]
Dividing \eqref{eq:dual-test} by \(\varepsilon^2\) yields
\[
 \liminf_{\varepsilon\to0}
 \frac{\HK^2(\rho(t+\varepsilon),\rho(t))}{\varepsilon^2}
 \geq 2\Diss(\rho(t))-\int A\,\dd\mu_0=\Diss(\rho(t)).
\]
The upper bound follows from \eqref{eq:metric-speed-upper} and
continuity of \(\Diss\) along the solution. Thus
\begin{equation}\label{eq:exact-speed}
 |\dot\rho(t)|_{\HK}^2=\Diss(\rho(t))\qquad(0<t<T_{\max}).
\end{equation}

Testing \eqref{eq:intro-flow} by one and using the no-flux
condition gives the mass balance
\begin{equation}\label{eq:positive-mass-law}
 m'(t)=-\int_\Omega\rho(t)\xi_{\rho(t)}\,\dd x .
\end{equation}
A positive classical density is stationary exactly when
\(\xi_\rho=0\). Indeed, testing stationarity by \(\xi_\rho\)
gives \(\Diss(\rho)=0\).

\subsection{Kernel estimates and the metric slope}\label{sec:kernel}
We work under \eqref{eq:kernel-splitting}--\eqref{eq:regular-assumptions}.

\emph{Estimates for the potential and its time derivative.}
Elliptic regularity for the mean-zero Green potential gives
\[
 \|\G[g]\|_{W^{2,q}}\leq C_q\|g\|_q,\qquad
 \|\G[g]\|_{C^{2,\gamma}}\leq C_\gamma\|g\|_{C^\gamma}
 \qquad(1<q<\infty,\ 0<\gamma<1).
\]
On a domain \(\partial_\nu\G[g]=0\). For \(Y\in L^q\), \(1<q<\infty\),
define \(\divN Y\) on \(W^{1,q'}\), \(q'=q/(q-1)\), by
\(\langle\divN Y,\eta\rangle=-\int_\Omega Y\cdot\nabla\eta\,\dd x\).
This agrees with the usual divergence for smooth fields with zero
normal component. For \(Y\in L^1\) we use the same pairing on smooth
tests up to the boundary. For \(1<q<\infty\), the mean-zero solution
\(w=\G[\divN Y]\) satisfies
\[
 \int_\Omega\nabla w\cdot\nabla\eta\,\dd x
       =-\int_\Omega Y\cdot\nabla\eta\,\dd x,\qquad
 \|w\|_{W^{1,q}}\leq C_q\|Y\|_q .
\]
For both \(L^q\) estimates see
\cite[Theorems~B.1 and~B.2]{BreitSchwarzacher25} on smooth bounded
domains in dimension \(n\geq2\). In one dimension they follow by
integration, and on the torus we use periodic elliptic regularity.
For the regular part,
\[
 W_{\mathrm r}[\divN Y](x)
 =-\int_\Omega\nabla_y W_{\mathrm r}(x,y)\cdot Y(y)\,\dd y .
\]
The bounded mixed derivatives and the Green estimates give
\begin{equation}\label{eq:kernel-flux}
 \|W[\divN Y+g]\|_{W^{1,q}}
 \leq C_q\bigl(\|Y\|_q+\|g\|_q\bigr)
 \qquad(1<q<\infty).
\end{equation}

\emph{Lower semicontinuity and integrability of the kernel.}
The kernel \(p_t\) of the Neumann or periodic heat semigroup
\(S_t=e^{t\Delta}\) is nonnegative. With
\(\Pi_0\) the projection onto constants, the factorization
\(S_t-\Pi_0=S_{1/2}(S_{t-1}-\Pi_0)S_{1/2}\) for \(t\geq1\) gives uniform
exponential decay of \(p_t-|\Omega|^{-1}\) by the \(L^2\) spectral gap and
the fixed-time \(L^1\)-to-\(L^2\) and \(L^2\)-to-\(L^\infty\) heat bounds.
Thus the representation
\[
 \mathcal G(x,y)=\int_0^\infty \bigl(p_t(x,y)-|\Omega|^{-1}\bigr)\,\dd t
\]
gives a symmetric lower semicontinuous kernel bounded below.
Indeed, \(\int_0^1p_t\,\dd t\) is an increasing limit of continuous
functions, and the centered tail is continuous.
In particular \(W_-\in L^\infty\). For \(q>\max\{1,n/2\}\), the
embedding \(W^{2,q}\subset L^\infty\) and duality bound \(W(x,\cdot)\)
uniformly in \(L^{q'}\). The rows are uniformly integrable since
\(\int_{\{|W(x,\cdot)|>R\}}|W(x,y)|\,\dd y\leq CR^{1-q'}\).
We also use
\[
 \|W[f]\|_{H^1}\leq C\|f\|_2,\qquad
 \|W[f]\|_{C^1}\leq C\|f\|_\infty .
\]

\emph{Testing against Lipschitz functions.}
Write \(\|\cdot\|_{\BL}\) for the dual norm to
\(\|\phi\|_\infty+\operatorname{Lip}_d(\phi)\).
For measures of bounded mass, \eqref{eq:dual} gives
\begin{equation}\label{eq:BL}
 \|\mu_1-\mu_0\|_{\BL}\leq C\HK(\mu_0,\mu_1).
\end{equation}
Indeed, if \(\delta=\HK(\mu_0,\mu_1)\) is small and \(\psi\) lies in
the unit ball of test functions, take \(\phi(\sigma)=\pm\delta\psi-2\sigma\delta^2\).
For larger \(\delta\) use the mass bound.

\emph{The descending slope.}
For every \(\rho\) with \(\F(\rho)<\infty\), define
\[
 |\partial\F|_{\HK}(\rho)
 :=\limsup_{\substack{\nu\to\rho\ {\rm in}\ \HK\\\nu\neq\rho}}
      \frac{(\F(\rho)-\F(\nu))_+}{\HK(\rho,\nu)} .
\]
This local slope is the weak upper gradient used in the definition
of a curve of maximal slope \cite[Theorem~1.2.5 and Definition~1.3.2]{AGS08}.

\begin{proposition}[Slope along the flow]\label{prop:slope}
At each positive time of a positive classical solution,
\[
 |\partial\F|_{\HK}(\rho(t))=\sqrt{\Diss(\rho(t))}.
\]
\end{proposition}

\begin{proof}
Fix \(t>0\) and write \(\rho=\rho(t)\). For a competitor \(\nu\)
of finite energy, set \(g=\nu-\rho\) and \(\delta=\HK(\nu,\rho)\).
For small \(\delta\), applying \eqref{eq:BL} to the regular kernel
and its first derivatives, and then to \(W_{\mathrm r}[g]\), yields
\[
 \|W_{\mathrm r}[g]\|_{C^1}\leq C\delta,\qquad
 |Q_{W_{\mathrm r}}(g)|\leq C\delta^2 .
\]
When \(\chi>0\), the Green quadratic form on this signed difference is
nonnegative. Indeed, writing \(\bar g=|\Omega|^{-1}\int_\Omega g\,\dd x\),
\[
 Q_{\mathcal G}(g)=\int_0^\infty\|S_{s/2}(g-\bar g)\|_2^2\,\dd s .
\]
To justify the interchange of integrals, use the small-time lower
bound and the exponential tail to obtain
\(\int_0^\infty|p_s(x,y)-|\Omega|^{-1}|\,\dd s\leq\G(x,y)+C\).
The right side is integrable against \(|g|\otimes|g|\) since \(\nu\)
has finite Green energy and \(\rho\) is bounded.

Convexity of the entropy and expansion of the interaction give
\[
 \F(\rho)-\F(\nu)
 \leq-\int_\Omega\xi_\rho g\,\dd x-\tfrac12 Q_W(g)
 \leq-\int_\Omega\xi_\rho g\,\dd x+C\delta^2 .
\]
Apply \eqref{eq:dual-test} with \(\mu_0=\rho\), \(\mu_1=\nu\),
\(\psi=-\xi_\rho\) and \(\varepsilon=\lambda\delta\) for fixed
\(\lambda>0\). After division by \(\varepsilon\delta\), we obtain
\[
 \frac{\F(\rho)-\F(\nu)}{\delta}
 \leq\frac{1}{2\lambda}+\frac{\lambda}{2}
       \int_\Omega\bigl(|\nabla\xi_\rho|^2+\xi_\rho^2\bigr)\,\dd\nu
       +O_\lambda(\delta).
\]
The integrand is continuous. Passing to the limit and minimizing
over \(\lambda>0\) gives \(|\partial\F|_{\HK}(\rho)\leq\sqrt{\Diss(\rho)}\).
If \(\Diss(\rho)>0\), the forward trajectory gives the reverse bound by
\eqref{eq:EDI} and \eqref{eq:exact-speed},
\[
 \lim_{\varepsilon\downarrow0}
 \frac{\F(\rho(t))-\F(\rho(t+\varepsilon))}
      {\HK(\rho(t),\rho(t+\varepsilon))}
 =\sqrt{\Diss(\rho(t))} .
 \qedhere
\]
\end{proof}

\section{Construction by localized minimizing movements}\label{sec:parabolic}

We prove \cref{thm:jko} under
\eqref{eq:kernel-splitting}--\eqref{eq:regular-assumptions}.
The discrete estimates first give a weak solution on an interval
determined by the initial mass. Boundedness and parabolic regularity
then yield a classical solution, whose uniqueness lets us follow the
iterates up to the maximal time. Unmarked integrals are over
\(\Omega\) with respect to \(\dd x\), or over \(\Ocl\) when a measure
is specified. We write
\[
 P_w=V+W[w],\qquad \xi_w=\log w+P_w,\qquad w\xi_w=w\log w+wP_w,
\]
with the last expression understood as zero on \(\{w=0\}\).

\subsection{Minimization on a mass ball}\label{sec:one-step}

Set \(K=\|W_-\|_\infty\). Minimizing \(a\log a-a+V(x)a\) over
\(a\geq0\) and using \(Q_W(w)\geq-Km(w)^2\) gives
\begin{equation}\label{eq:low}
 \F(w)\geq|\Omega|-\int e^{-V}-\tfrac12 K m(w)^2 .
\end{equation}
On a mass ball the interaction is narrowly lower semicontinuous
by convergence of product measures and lower semicontinuity of \(W\).
The convex dual formula gives the same property for the entropy,
with value \(+\infty\) on measures with a singular part.

\begin{remark*}[Attractive singularities]
For attractive singularities allowed by \eqref{eq:kernel-tail},
the JKO objective can be unbounded below even at fixed mass.
For the uniform density of mass \(m>0\)
on an interior ball of radius \(\varepsilon\), the entropy is
\(nm\log(1/\varepsilon)+O(1)\) and the distance term in
\(\Phi_\tau(\cdot\mid\mu)\) stays bounded for fixed \(\tau,\mu\).
If \(W(x,y)=-|x-y|^{-\beta}\) near the diagonal, \(0<\beta<n\),
the interaction energy scales as \(-c_{n,\beta}m^2\varepsilon^{-\beta}\)
with \(c_{n,\beta}>0\), so the objective tends to \(-\infty\) for
every \(m>0\). For \(W(x,y)=\kappa\log|x-y|\) near the diagonal,
\(\kappa>0\), the interaction contributes
\(-\tfrac{\kappa}{2}m^2\log(1/\varepsilon)+O(1)\), giving the same
conclusion for \(m>2n/\kappa\).
\end{remark*}

For the variational interpolation in \cref{sec:recovery}, we allow
the time step \(s\) to vary in \((0,\tau]\) while keeping the mass
bound \(L_\tau\) fixed. Given \(\mu\in\mathcal M_+(\Ocl)\), we minimize
\[
 \Phi_s(w\mid\mu)=\F(w)+\frac{\HK^2(w,\mu)}{2s}
 \qquad\text{over }w\in\mathcal S_\tau .
\]
Compactness and comparison with zero give a minimizer of finite energy.
Taking \(s=\tau\) and \(\mu=\rho^{i-1}\) recovers \eqref{eq:jko}.
For small \(\tau\), \(\rho_0\in\mathcal S_\tau\), so comparison
with \(\rho^{i-1}\) gives
\begin{equation}\label{eq:min}
 \F(\rho^i)+\frac{d_i^2}{2\tau}\leq \F(\rho^{i-1}),\qquad
 d_i=\HK(\rho^i,\rho^{i-1}).
\end{equation}

\begin{lemma}[Unrestricted minimization]\label{lem:unrestricted}
For every \(\tau>0\) and \(\mu\in\mathcal M_+(\Ocl)\),
\[
 \begin{aligned}
 \argmin_{w\in\mathcal M_+(\Ocl)}\Phi_\tau(w\mid\mu)
     &\ne\varnothing &&\text{if \(W\) is copositive},\\
 \inf_{w\in\mathcal M_+(\Ocl)}\Phi_\tau(w\mid\mu)
     &=-\infty &&\text{otherwise}.
 \end{aligned}
\]
Suppose \(W\) is copositive and fix an admissible \(\rho_0\).
There exists \(\tau_0>0\) such that for every \(0<\tau<\tau_0\)
and every \(\mu\in\mathcal M_+(\Ocl)\) with \(\F(\mu)\leq\F(\rho_0)\),
\[
 \argmin_{w\in\mathcal M_+(\Ocl)}\Phi_\tau(w\mid\mu)
 =\argmin_{w\in\mathcal S_\tau}\Phi_\tau(w\mid\mu)
 \subseteq\{w\in\mathcal S_\tau:m(w)<L_\tau\}.
\]
For these \(\tau\), the constrained and unrestricted schemes starting
from \(\rho^0=\rho_0\)
generate the same sequences of iterates.
\end{lemma}

\begin{proof}
In the copositive case Jensen's inequality gives
\[
 \F(w)\geq |\Omega|+m(w)\bigl(\log(m(w)/|\Omega|)-1+\min V\bigr).
\]
The right-hand side tends to \(+\infty\) as \(m(w)\to\infty\).
Since \(\Phi_\tau(\cdot\mid\mu)\geq\F\) and \(\Phi_\tau(0\mid\mu)<\infty\),
we may restrict the minimization to a mass ball. Compactness and lower
semicontinuity then give a minimizer.

The boundedness of \(\rho_0\) and the uniform bound on the absolute
row integrals of \(W\) give \(\F(\rho_0)<\infty\). Thus
\[
 M_0:=\sup\{m(w):w\in\mathcal M_+(\Ocl),\ \F(w)\leq\F(\rho_0)\}<\infty .
\]
Since \(L_\tau\to\infty\), choose \(\tau_0>0\) so that \(L_\tau>M_0\)
for \(0<\tau<\tau_0\). If \(\F(\mu)\leq\F(\rho_0)\), every
unrestricted minimizer \(w\) satisfies
\[
 \F(w)\leq\Phi_\tau(w\mid\mu)\leq\Phi_\tau(\mu\mid\mu)
 =\F(\mu)\leq\F(\rho_0).
\]
Hence \(m(w)\leq M_0<L_\tau\). The minimizer sets coincide, and
induction gives the claim for all iterates.

If \(Q_W(f)<0\) for some nonnegative \(f\in L^1\), monotone convergence
for the positive and negative parts of the kernel gives
\(Q_W(\min\{f,j\})\to Q_W(f)\). Choose a bounded truncation \(g\)
with \(Q_W(g)<0\). For any \(\mu\), the zero plan in \eqref{eq:LET}
gives \(\HK^2(\lambda g,\mu)\leq4(\lambda m(g)+m(\mu))\).
Since \(\F(\lambda g)=\tfrac12\lambda^2Q_W(g)+O(\lambda\log\lambda)\),
we obtain \(\Phi_\tau(\lambda g\mid\mu)\to-\infty\) as \(\lambda\to\infty\).
\end{proof}

\subsection{Radial variations and the existence time}\label{sec:radial}

For \(0<s\leq\tau\) and \(\mu\in\mathcal M_+(\Ocl)\), let
\(\nu=w\,\dd x\) minimize \(\Phi_s(\cdot\mid\mu)\) on \(\mathcal S_\tau\).
Put \(m=m(\nu)\), \(m_-=m(\mu)\) and \(D=\HK(\nu,\mu)\).
Even if \(m=L_\tau\), \(r\nu\in\mathcal S_\tau\) for \(0<r\leq1\), so the
objective has nonpositive left derivative at \(r=1\). For an optimal
plan \(\gamma\) in \eqref{eq:LET},
the scaling law \eqref{eq:cone} and the definition of \(\F\) give
\[
 \begin{aligned}
  \left.\frac{\dd}{\dd r}\HK^2(r\nu,\mu)\right|_{r=1}
    &=4(m-|\gamma|)=2\bigl(m-m_-+\tfrac14D^2\bigr),\\
  \left.\frac{\dd}{\dd r}\F(rw)\right|_{r=1}
    &=\int w(\log w+V)+Q_W(w)=\int w\xi_w .
 \end{aligned}
\]
Both derivatives exist at finite energy, including for densities
that vanish on sets of positive volume. Since \(-a\log a\leq 1/e\),
we obtain
\begin{equation}\label{eq:radial}
 m-m_-+\tfrac14D^2\leq -s\int w\xi_w
 \leq s\bigl(|\Omega|/e+\|V_-\|_\infty m+K m^2\bigr).
\end{equation}
Equality holds in the first inequality when \(m<L_\tau\), since then
both variations are allowed. As \(-\int w\xi_w=2(J(w)-\F(w))\),
the full step gives \eqref{eq:discrete-mass}.

\begin{lemma}[Uniform time interval]\label{lem:window}
For \(M>0\) put \(T_M=[8C_0(1+M)]^{-1}\), with \(C_0\) as in
\eqref{eq:existence-time}. For all sufficiently small \(\tau\),
if \(m_k\leq M\), then \(1+m_{k+j}\leq2(1+M)<L_\tau\) for every
\(0\leq j\leq\lceil T_M/\tau\rceil\).
\end{lemma}

\begin{proof}
Take \(\tau\leq T_M\) small enough that \(\tau C_0(1+L_\tau)\leq1/2\)
and \(L_\tau>2(1+M)\). With \(z_i=1+m_i\), \eqref{eq:radial} gives
\[
 z_i-z_{i-1}\leq C_0\tau z_i^2\leq\tfrac12 z_i,\qquad
 \frac{1}{z_{i-1}}-\frac{1}{z_i}\leq C_0\tau\frac{z_i}{z_{i-1}}\leq2C_0\tau .
\]
Summing for \(j\tau\leq T_M+\tau\leq2T_M\) yields
\(1/z_{k+j}\geq 1/(1+M)-4C_0T_M=1/[2(1+M)]\).
\end{proof}

\subsection{The discrete Euler equation}\label{sec:discrete}

Since mass is continuous in \(\HK\), a constrained minimizer \(\nu\)
with \(m(\nu)<L_\tau\) is a local minimizer of the unrestricted
functional. In particular, if \(f\) is bounded, then
\((1+\varepsilon f)\nu\in\mathcal S_\tau\) for all sufficiently small
\(|\varepsilon|\).

\begin{proposition}[Dissipation and consistency]\label{prop:discrete}
Fix \(\tau>0\), a time step \(0<s\leq\tau\) and a measure
\(\mu\in\mathcal M_+(\Ocl)\) with \(m(\mu)>0\). Suppose that
\[
 \nu=w\,\dd x\in
 \argmin_{\eta\in\mathcal S_\tau}\Phi_s(\eta\mid\mu)
 \qquad\text{and}\qquad m(\nu)<L_\tau .
\]
Then \(w\) has a strictly positive Lipschitz representative on
\(\Ocl\) and
\begin{equation}\label{eq:exact}
 \HK^2(\nu,\mu)=s^2\Diss(w).
\end{equation}
For every \(\phi\in C^2(\Ocl)\),
\begin{equation}\label{eq:weak}
 \left|\int\phi\,\dd(\nu-\mu)+s\int
 \bigl[\nabla\phi\cdot(\nabla w+w\nabla P_w)+\phi w\xi_w\bigr]\right|
 \leq C\|\phi\|_{C^2}\HK^2(\nu,\mu).
\end{equation}
The constant depends only on the domain. The tests are unrestricted
at the boundary.
\end{proposition}

\begin{proof}
As in \cite[Appendix~C.2]{SKSH26}, we work from the new measure
\(\nu\) to the old measure \(\mu\). Let \(\gamma\) be an optimal
plan in \eqref{eq:LET} with marginals \(a\nu\) and \(b\mu\).
Varying \(w\) with \(\gamma\) fixed identifies \(a-1\) with
\(s\xi_w/2\). We then use the contact condition and disintegrate
\(\gamma\) to recover \(\mu\) without a Monge map, even when
\(\mu\) vanishes on an open set. The terms \(a-1\) and \(\nabla a\)
give the reaction and transport parts of \eqref{eq:exact}, respectively.

\emph{Varying the new density.}
Inserting \eqref{eq:LET} into the objective makes \((\nu,\gamma)\)
a joint minimizer over measures and plans. We keep \(\gamma\) fixed
throughout the variation. If \(w=0\) on a set \(A\) of positive
volume, then \(\gamma_1(A)=0\). Replacing \(w\) by
\(w+\varepsilon\mathbf1_A\) increases the first marginal entropy by
\(\varepsilon|A|\), while
\[
 \F(w+\varepsilon\mathbf1_A)-\F(w)
       =\varepsilon\log\varepsilon\,|A|+O(\varepsilon).
\]
The interaction contributes \(O(\varepsilon)\) by symmetry and the
uniform bound on the absolute row integrals of \(W\). Since
\(m(\nu)<L_\tau\), we have \(w+\varepsilon\mathbf1_A\in\mathcal S_\tau\)
for small \(\varepsilon>0\).
This perturbation strictly decreases the joint objective, so \(w>0\) a.e.

Now let \(f\) be bounded and set
\(\nu_\varepsilon=(1+\varepsilon f)\nu\), allowing either sign of
\(\varepsilon\) near zero. The density of \(\gamma_1\) with respect to \(\nu_\varepsilon\) is
\(a/(1+\varepsilon f)\). Hence
\[
 \int H\left(\frac{a}{1+\varepsilon f}\right)\,\dd\nu_\varepsilon
      -\int H(a)\,\dd\nu
 =\varepsilon\int f\,\dd\nu-\int\log(1+\varepsilon f)\,\dd\gamma_1 .
\]
We may differentiate the energy since both \(\int|w\log w|\) and
\(\iint |W(x,y)|w(x)w(y)\,\dd x\,\dd y\) are finite. Symmetry gives
\[
 0=\int f\xi_w\,\dd\nu+\frac2s\left(\int f\,\dd\nu-\int f\,\dd\gamma_1\right)
   =\int f\left(\xi_w+\frac{2(1-a)}s\right)\,\dd\nu .
\]
As \(f\) is arbitrary and \(w>0\) a.e., we conclude that
\begin{equation}\label{eq:a}
 a=1+\tfrac{s}{2}\xi_w\quad\dd x\text{-a.e.}
\end{equation}

\emph{Regularity for one step.}
The density \(a\) is nonnegative. By \eqref{eq:a},
\(\log^+w\leq w\) and the absolute row bound imply \(a\in L^1(\dd x)\).
Since \(\nu\) is equivalent
to volume measure, we may integrate \eqref{eq:contact} in \(x\) to get
\[
 b(y)\int a\,\dd x\geq\int c(x,y)\,\dd x\geq c_0>0
 \qquad\text{for }\mu\text{-a.e. }y .
\]
The last integral is continuous and positive on the compact space
\(\Ocl\). Thus \(b\) is bounded away from zero \(\mu\)-a.e.

We recover \(a\) from \(b\) by setting
\[
 A(x)=\operatorname*{ess\,sup}_{y\,(\mu)}\frac{c(x,y)}{b(y)} .
\]
This function is Lipschitz for \(d\), and \(A\leq a\) a.e. by
\eqref{eq:contact}. Using a countable dense set and continuity in
\(x\), we obtain \(A(x)b(y)\geq c(x,y)\) simultaneously for all \(x\)
for \(\mu\)-a.e. \(y\). In particular this holds \(\gamma\)-a.e.,
where \(c(x,y)=a(x)b(y)\). Thus \(A=a\) almost everywhere for
the first marginal \(a\nu\), hence a.e. on \(\{a>0\}\). On the
remaining set both vanish a.e.

Taking \(A\) as representative of \(a\), we can write
\[
 w=\exp\left(\frac{2(a-1)}s-P_w\right).
\]
The lower bound on \(P_w\) first gives an upper bound on \(w\).
Elliptic regularity now gives \(P_w\in C^1\), so this formula makes
\(w\) Lipschitz and bounded away from zero. These bounds may depend
on \(s\).

\emph{Direction at contact.}
For \(\gamma\)-almost every \((x,y)\), \(x\) is interior, \(a\) is
differentiable at \(x\), and \(\ell=d(x,y)<\pi\).
When \(\ell>0\), take a minimizing geodesic and let \(e\) be its initial
unit direction. Its initial segment is straight. Choose
\(z=x+\delta e\) on this segment, with \(0<\delta<\ell\) smaller
than the radius of a flat ball around \(x\) in the interior.
For small \(v\), the straight segment from \(x+v\) to \(z\) gives
\[
 d(x+v,y)\leq|x+v-z|+\ell-\delta .
\]
By \eqref{eq:contact} and the choice of representative, we obtain
the smooth lower support
\[
 a(x+v)\geq\frac{c(x+v,y)}{b(y)}
 \geq \frac{1}{b(y)}
       \cos^2\left(\frac{|x+v-z|+\ell-\delta}{2}\right)
\]
with equality at \(v=0\). Differentiating at the point of contact
gives
\[
 p(x):=\nabla a(x)=\frac{\sin\ell}{2b(y)}\,e
                  =a(x)\tan(\ell/2)e .
\]
For \(\ell=0\) the contact inequality directly gives \(p=0\).
In either case,
\[
 Q(x):=a(x)^2+|p(x)|^2
      =\frac{a(x)^2}{\cos^2(\ell/2)}
      =\frac{a(x)}{b(y)}
 \qquad\gamma\text{-a.e.}
\]
The argument uses only the initial segment of a geodesic and
therefore allows paths that later meet the boundary.

\emph{Recovering the old measure.}
Disintegrating the plan with respect to its first marginal gives
\[
  \gamma(\dd x,\dd y)=a(x)\nu(\dd x)K_x(\dd y).
\]
On \(\{a=0\}\) we may take any probability measure for \(K_x\),
since \(p=0\) and hence \(Q=0\) a.e. there. The second marginal
is \(b\mu\), with \(b>0\) \(\mu\)-a.e. Thus for every bounded Borel
function \(\phi\),
\begin{equation}\label{eq:reconstruct-old}
 \int\phi\,\dd\mu=\int\frac{\phi(y)}{b(y)}\,\gamma(\dd x,\dd y)
    =\iint Q(x)\phi(y)K_x(\dd y)\,\nu(\dd x).
\end{equation}
In particular, \(m(\mu)=\int Q\,\dd\nu\). Since
\(|\gamma|=\int a\,\dd\nu\), the cone law \eqref{eq:cone} yields
\begin{equation}\label{eq:one-step-cost}
 \begin{aligned}
 \tfrac14\HK^2(\nu,\mu)
    &=m(\nu)+m(\mu)-2|\gamma|\\
    &=\int(1+Q-2a)\,\dd\nu
     =\int\bigl((a-1)^2+|p|^2\bigr)\,\dd\nu .
 \end{aligned}
\end{equation}
By \eqref{eq:a}, \(a-1=s\xi_w/2\) and \(p=s\nabla\xi_w/2\)
a.e. This proves \eqref{eq:exact}. Compare
\cite[Theorem~2.6]{SKSH26} for a related identity with different
normalization and regularity assumptions.

\emph{Short geodesics at the boundary.}
To derive \eqref{eq:weak} from \eqref{eq:reconstruct-old}, we need
to compare \(y-x\) with the initial direction \(e\) even when the
straight chord leaves the domain. We claim that
\[
 y-x=\ell e+O(\ell^2)
\]
uniformly for small \(\ell>0\). On the torus this is immediate in
a flat lift.

On a bounded domain, write \(r=|x-y|\). The chord lies at most
\(Cr^2\) outside the domain, since the signed distance has bounded
second derivatives in a fixed boundary collar. Projecting the exterior
pieces to the boundary increases length by a factor at most \(1+Cr^2\)
by the tubular projection formula. Hence
\[
 r\leq d(x,y)\leq r+Cr^3 .
\]
Let \(z\) be a unit-speed minimizing geodesic from \(x\) to \(y\).
Applying this estimate to its initial segments gives
\[
 v(t)=\frac{z(t)-x}{t},\qquad 1-Ct^2\leq |v(t)|\leq1
 \qquad(0<t\leq\ell).
\]
The two successive half-chords have average velocities \(v(t/2)\) and
\(2v(t)-v(t/2)\), each of norm at most one. Consequently
\[
 |v(t)-v(t/2)|^2
   =\tfrac12\bigl(|v(t/2)|^2+|2v(t)-v(t/2)|^2\bigr)-|v(t)|^2
   \leq Ct^2.
\]
Summing over dyadic scales and using \(v(t/2^j)\to e\) gives
\(|v(t)-e|\leq Ct\). Taking \(t=\ell\) proves the claim.

\emph{Consistency.}
Set \(E=(a-1)^2+|p|^2\), so \(Q-1=2(a-1)+E\).
For \(\nu(\dd x)K_x(\dd y)\)-a.e. pair with \(E\) small, \(a\) is
close to \(1\) and \(\ell=2\arctan(|p|/a)\). The preceding estimate
therefore gives
\[
 y-x=2p+O\bigl(|p||a-1|+|p|^2\bigr)=2p+O(E).
\]
Taylor's formula, using a bounded \(C^2\) extension across the
boundary, now yields
\[
 \begin{aligned}
 Q(x)\phi(y)-\phi(x)
   &=(Q(x)-1)\phi(x)+Q(x)\bigl(\phi(y)-\phi(x)\bigr)\\
   &=2(a-1)\phi(x)+2p\cdot\nabla\phi(x)
                      +O\bigl(\|\phi\|_{C^2}E\bigr).
 \end{aligned}
\]
The second line also holds when \(E\) is bounded away from zero,
including \(a=0\), since \(Q+1+|p|\leq CE\).

Integrating against \(K_x(\dd y)\nu(\dd x)\) and using
\eqref{eq:reconstruct-old} and \eqref{eq:a} gives
\[
 \int\phi\,\dd(\mu-\nu)
   =s\int w(\phi\xi_w+\nabla\phi\cdot\nabla\xi_w)
        +O\left(\|\phi\|_{C^2}\int E\,\dd\nu\right).
\]
Since \(w\nabla\xi_w=\nabla w+w\nabla P_w\),
\eqref{eq:one-step-cost} gives \eqref{eq:weak}.
\end{proof}

\subsection{Compactness and the weak no-flux equation}\label{sec:weak}

The pointwise bounds in \cref{prop:discrete} may deteriorate as
\(\tau\downarrow0\). We use the mass and dissipation bounds to pass to
the weak equation and prove an \(L^\infty\) bound directly for the
limit in \cref{sec:weak-bound}.

Fix \(S>0\) and suppose the masses through \(N=\lceil S/\tau\rceil\) are bounded by
\(R\) for all small \(\tau\), as holds for \(S=T_{m(\rho_0)}\) by
\cref{lem:window}. For small \(\tau\) we have \(m_i\leq R<L_\tau\)
for \(1\leq i\leq N\). Since \(m(\rho_0)>0\), \cref{prop:discrete}
gives \(\rho^i>0\) by induction. Summing \eqref{eq:min}
and applying \eqref{eq:low} and \eqref{eq:exact} gives
\begin{equation}\label{eq:descent}
 \int_0^S\Diss(\rho_\tau)\,\dd t
 \leq\sum_{i=1}^N \tau\Diss(\rho^i)
 =\sum_{i=1}^N\frac{d_i^2}{\tau}\leq C_R .
\end{equation}
The constant \(C_R\) may depend on the initial energy. By Cauchy--Schwarz,
\[
 \HK(\rho_\tau(t),\rho_\tau(s))
 \leq\sum_{i=\lceil s/\tau\rceil+1}^{\lceil t/\tau\rceil}d_i
 \leq C_R^{1/2}(t-s+\tau)^{1/2}\qquad(0\leq s\leq t\leq S).
\]
Fix a sequence \(\tau\downarrow0\). By compactness of the fixed mass
ball \(m(w)\leq R\) and a diagonal argument on a countable dense set
of times, the piecewise constant interpolants \(\rho_\tau\) converge
along a subsequence,
uniformly in \(\HK\) on \([0,S]\), to a continuous curve \(\rho\) with
\(\rho(0)=\rho_0\). We keep the same notation for this subsequence.
Lower semicontinuity gives \(\F(\rho(t))\leq\F(\rho_0)\), so \(\rho(t)\)
is a density at every time.

\emph{Spatial estimates.}
For \(w=\rho^i\), \(1\leq i\leq N\), write \(g=\G[w]\),
\(\bar w=m(w)/|\Omega|\) and \(P_{\mathrm r}=V+\Wreg[w]\).
The Green equation with Neumann or periodic data gives
\[
 \int w\nabla\log w\cdot\nabla g
    =\int\nabla w\cdot\nabla g
    =\int w(w-\bar w)=\int(w-\bar w)^2.
\]
Expanding the square and using \(\|P_{\mathrm r}\|_{C^2}\leq C_R\) gives
\begin{equation}\label{eq:fish}
 \begin{aligned}
 &4\int|\nabla\sqrt w|^2
   +2\chi\int(w-\bar w)^2+\chi^2\int w|\nabla g|^2\\
 &\qquad=\int w|\nabla\log w+\chi\nabla g|^2
   =\int w|\nabla\xi_w-\nabla P_{\mathrm r}|^2
   \leq 2\Diss(w)+C_R.
 \end{aligned}
\end{equation}
The reaction term controls the positive part of the logarithm.
Indeed, \(P_w\geq-C_R\) implies
\[
 \int w(\log^+ w)^2\leq 2\int w\xi_w^2+C_R\leq 2\Diss(w)+C_R .
\]
Both estimates are independent of any \(L^\infty\) bound on the iterates.

\emph{Strong convergence.}
By \eqref{eq:BL}, \(\rho_\tau\to\rho\) uniformly in time in
\(\|\cdot\|_{\BL}\). Compactness of \(W^{1,1}\subset L^1\) gives
\[
 \|f\|_1\leq\varepsilon\|f\|_{W^{1,1}}+C_\varepsilon\|f\|_{\BL}
 \qquad(\varepsilon>0).
\]
Indeed, otherwise a counterexample sequence with \(\|f\|_1=1\)
would converge in \(L^1\) along a subsequence to zero.
By \eqref{eq:descent}, \eqref{eq:fish} and
\(\|\nabla\rho_\tau\|_1\leq2\sqrt R\,\|\nabla\sqrt{\rho_\tau}\|_2\),
\(\rho_\tau\) is bounded in \(L^1_tW^{1,1}_x\). Apply the inequality to
\(\rho_\tau-\rho_{\tau'}\), integrate in time, let \(\tau,\tau'\downarrow0\) along
the subsequence and then send \(\varepsilon\) to zero. We obtain
\[
 \rho_\tau\to\rho\quad\text{in }L^1,\qquad
 \sqrt{\rho_\tau}\to\sqrt\rho\quad\text{in }L^2,\qquad
 \nabla\sqrt{\rho_\tau}\rightharpoonup\nabla\sqrt\rho\quad\text{in }L^2
\]
on \((0,S)\times\Omega\). Hence
\(\nabla\rho_\tau=2\sqrt{\rho_\tau}\,\nabla\sqrt{\rho_\tau}\) converges against bounded
tests, and the logarithmic bound gives \(\rho_\tau\log\rho_\tau\to\rho\log\rho\)
in \(L^1\) by uniform integrability. The mixed derivatives of
\(\Wreg\) give \(\|\Wreg[\rho_\tau-\rho]\|_{C^1}\leq C\|\rho_\tau-\rho\|_{\BL}\to0\)
uniformly in time.

\emph{The Green terms.}
When \(\chi>0\), \eqref{eq:fish} gives \(\rho_\tau\rightharpoonup\rho\) in
space-time \(L^2\). Compactness of \(\G:L^2\to H^1\) gives
\[
 \|\G[f]\|_{H^1}\leq\varepsilon\|f\|_2+C_\varepsilon\|f\|_{\BL}
\]
by the same contradiction argument with weak \(L^2\) compactness.
Taking \(f=\rho_\tau-\rho\) and the \(L^2\) norm in time yields
\(\G[\rho_\tau]\to\G[\rho]\) in \(L^2_tH^1_x\). Thus \(\rho_\tau\G[\rho_\tau]\) and
\(\rho_\tau\nabla\G[\rho_\tau]\) converge weakly in space-time \(L^1\) to the
corresponding products for \(\rho\). These terms are absent for \(\chi=0\).

\emph{Passage to the limit.}
Set \(F=\nabla\rho+\rho b\), \(b=\nabla P_\rho\) and \(f=-\rho\log\rho-\rho P_\rho\).
Let \(\varphi\) be smooth up to the boundary and vanish near \(S\).
Extend it by zero for \(t\geq S\) and write \(\varphi_i=\varphi(i\tau,\cdot)\).
Testing \eqref{eq:weak} with \(\varphi_{i-1}\) incurs a total error
of at most \(C_\varphi\sum_{i=1}^N d_i^2=O(\tau)\) by \eqref{eq:descent}.
Since \(\varphi_N=0\), summation by parts gives
\[
 \begin{aligned}
 \sum_{i=1}^N\int (\rho^i-\rho^{i-1})\varphi_{i-1}
    &=-\int\rho_0\varphi_0-\sum_{i=1}^N\int \rho^i(\varphi_i-\varphi_{i-1})\\
    &=-\int\rho_0\varphi_0-\int_0^S\!\int \rho_\tau\partial_t\varphi\,\dd t .
 \end{aligned}
\]
The left-endpoint tests converge uniformly in space and time along
with their spatial derivatives. Passing to the limit gives
\begin{equation}\label{eq:weak-limit}
 \int\rho_0\varphi(0)+\int_0^S\!\int
  (\rho\partial_t\varphi-F\cdot\nabla\varphi+f\varphi)\,\dd t=0 .
\end{equation}
In particular \(\partial_t\rho=\divN F+f\), where \(b\in L^2(0,S;H^1)\),
\(f\in L^1\), and
\begin{equation}\label{eq:weighted}
 \int_0^S\!\int\frac{|\nabla\rho|^2+|F|^2}{1+\rho}\,\dd t<\infty .
\end{equation}
Indeed, \(|\nabla\rho|^2/(1+\rho)\leq4|\nabla\sqrt\rho|^2\) and
\(|\rho b|^2/(1+\rho)\leq \rho|b|^2\). The latter is integrable by
\eqref{eq:fish} and Fatou's lemma, using almost everywhere convergence
of \(\rho_\tau\) and the potential gradients along a subsequence.

\emph{Initial trace.}
Narrow convergence and \(\F(\rho(t))\leq\F(\rho_0)\) imply energy
convergence at zero by lower semicontinuity. We show more generally
that narrow convergence \(w_j\to w\) with \(\F(w_j)\to\F(w)<\infty\)
implies strong \(L^1\) convergence. Separate lower semicontinuity of
the entropy and interaction and continuity of the confinement term
give \(\int H(w_j)\to\int H(w)\). For \(a,b\geq0\),
\begin{equation}\label{eq:midpoint}
 \tfrac12 H(a)+\tfrac12 H(b)-H((a+b)/2)
 \ \geq\ \frac{(a-b)^2}{4(a+b)},
\end{equation}
with zero at \(a=b=0\). Indeed, for \(a+b>0\) substitute
\(a,b=(a+b)(1\pm z)/2\) and use that
\((1+z)\log(1+z)+(1-z)\log(1-z)\) has second derivative
\(2/(1-z^2)\geq2\) for \(|z|<1\), extending by continuity.
Integrating \eqref{eq:midpoint} and using lower semicontinuity at the
midpoint gives \(\int(w_j-w)^2/(w_j+w)\to0\). Thus by Cauchy--Schwarz,
\[
 \|w_j-w\|_1^2\leq\bigl(m(w_j)+m(w)\bigr)
                    \int\frac{(w_j-w)^2}{w_j+w}\longrightarrow0.
\]
Applied to \(\rho(t_j)\) for arbitrary \(t_j\downarrow0\), this proves
the strong trace.

\subsection{A bound for the weak solution}\label{sec:weak-bound}
The limit \(\rho\) satisfies \eqref{eq:weak-limit} with a strong \(L^1\)
initial trace. We do not yet know that \(\nabla\rho,F\in L^2\).
To compare \(\rho\) with a smooth time-independent upper bound \(U\),
we approximate \((\rho-U)_+\) by \(\beta(\rho-U)\) with \(\beta''\) supported
in \([0,\varepsilon]\). Where \(\beta''(\rho-U)\ne0\), we have
\(\rho\leq U+\varepsilon\), so \eqref{eq:weighted} gives both \(L^2\) bounds.

\begin{lemma}[Truncation identity]\label{lem:chain}
Let \(U\) be smooth on \(\Ocl\), let \(\beta\in C^2(\R)\) have
bounded derivative and compactly supported second derivative, and put
\(v=\rho-U\). In distributions on \((0,S)\),
\begin{equation}\label{eq:chain}
 \frac{\dd}{\dd t}\int\beta(v)
 =\int\beta'(v) f-\int\beta''(v)\nabla v\cdot F .
\end{equation}
The identity can be integrated from zero using \(v(0)=\rho_0-U\).
\end{lemma}

\begin{proof}
We give the argument near the boundary. After a rigid motion, flatten
the boundary by \(x=\Psi(y)=(y',y_n+\sigma(y'))\), whose Jacobian
determinant is one. In this chart
\[
 \widetilde\rho=\rho\circ\Psi,\quad \widetilde F=(D\Psi)^{-1}F\circ\Psi,
 \quad \widetilde f=f\circ\Psi,\quad \widetilde U=U\circ\Psi .
\]
Extend \(\widetilde\rho,\widetilde f,\widetilde U\) and the tangential
flux components evenly and the normal flux component oddly across
\(y_n=0\). In \eqref{eq:weak-limit} we may test up to the boundary.
Using the sum of the two reflected tests therefore yields
\(\partial_t\widetilde\rho=\diver_y\widetilde F+\widetilde f\)
on the full chart. The reflected \(\widetilde U\) is Lipschitz,
and \eqref{eq:weighted} holds locally for the reflected fields
since \(\rho\in L^1_tW^{1,1}_x\) and the coordinate derivatives are bounded.

On smaller charts away from the time endpoints, convolve this equation
in space and time with a nonnegative mollifier even in the normal
variable. Denote convolution by a superscript \(\delta\) and put
\(v_\delta=\widetilde\rho^\delta-\widetilde U\). Let \(\zeta\) be the
even extension of a spatial partition cutoff. Testing the mollified
equation by \(\zeta\beta'(v_\delta)\) gives, in time distributions,
\[
 \begin{aligned}
 \frac{\dd}{\dd t}\int \zeta\beta(v_\delta)\,\dd y
   &=\int\beta'(v_\delta)
       \bigl(\zeta\widetilde f^\delta-\nabla\zeta\cdot\widetilde F^\delta\bigr)\,\dd y\\
   &\quad-\int\zeta\beta''(v_\delta)
               \nabla v_\delta\cdot\widetilde F^\delta\,\dd y .
 \end{aligned}
\]
The spatial test is Lipschitz, which suffices for the mollified
equation. To pass to the limit in the last integral, apply
Cauchy--Schwarz with \(Z=\nabla\widetilde\rho\) or \(Z=\widetilde F\)
to get
\[
 |Z^\delta|^2\leq (1+\widetilde\rho^\delta)
                  \left(\frac{|Z|^2}{1+\widetilde\rho}\right)^\delta .
\]
On the support of \(\beta''(v_\delta)\), \(\widetilde\rho^\delta\)
is bounded. The convolutions of the integrable ratios converge
locally in \(L^1\), so all gradient products with
\(\beta''\) are uniformly integrable. Almost everywhere convergence
and Vitali's theorem give their limits. The terms with \(\beta'\)
pass by boundedness and strong \(L^1\) convergence of the mollified
flux and source. The time primitive converges in \(L^1\) since
\(\beta\) is Lipschitz.

Restrict by symmetry to the half-chart and return to the original
coordinates. The interior argument is identical without reflection.
Summing over the partition cancels the cutoff gradients and proves
\eqref{eq:chain}. Its right side is integrable up to zero, and the
strong \(L^1\) trace identifies the integration constant.
\end{proof}

\begin{proposition}[Bounded weak solution and initial trace]\label{prop:bound}
The limit \(\rho\) belongs to \(L^\infty((0,S)\times\Omega)\) with a bound
depending only on \(R,\|\rho_0\|_\infty\), the domain and the coefficients.
Moreover,
\begin{equation}\label{eq:weak-class}
 \rho\in C([0,S];L^2)\cap L^2(0,S;H^1),\qquad
 \partial_t\rho\in L^2(0,S;(H^1)'),\qquad \rho(0)=\rho_0 .
\end{equation}
\end{proposition}

\begin{proof}
\emph{Positive parts.}
For \(v=\rho-U\) as in \cref{lem:chain}, write \(B=\nabla U+U b\)
and \(F=\nabla v+vb+B\). We require \(U\geq\rho_0\) in \(\Omega\)
and \(B\cdot\nu\geq0\) on \(\partial\Omega\). In \eqref{eq:chain}
take smooth approximations of \(v_+\) with \(\beta'=0\) on
\((-\infty,0]\), \(\beta'=1\) on \([\varepsilon,\infty)\) and
\(0\leq\beta''\leq C/\varepsilon\). Completing the square on
\(0<v<\varepsilon\) gives
\[
 -\beta''(v)\nabla v\cdot(\nabla v+v b)
 \leq \tfrac14\beta''(v)v^2|b|^2\leq C\varepsilon|b|^2.
\]
For the remaining term, \(B\in L^2_tH^1_x\) and the truncated
gradient bound gives \(\beta'(v)\in L^2_tH^1_x\). Integration by
parts and the sign of the normal flux yield
\[
 -\int B\cdot\nabla\beta'(v)
 =\int\beta'(v)\diver B-\int_{\partial\Omega}\beta'(v)B\cdot\nu\,\dd S
 \leq\int\beta'(v)\diver B .
\]
On the torus the boundary integral is absent. Integrating in time,
using \(v(0)_+=0\) and letting \(\varepsilon\downarrow0\), we obtain
\begin{equation}\label{eq:pos}
 \int (\rho(t)-U)_+\leq\int_0^t\int_{\{\rho>U\}}(f+\diver B)\,\dd x\,\dd r
 \quad\text{for a.e. }t.
\end{equation}

\emph{Choice of the upper bound.}
The \(C^2\) norm of \(P_{\mathrm r}=V+\Wreg[\rho]\) is controlled by
\(R\). On a bounded domain choose a smooth \(\psi\) with
\(\partial_\nu\psi=1\) by extending the signed distance from a
boundary collar. Set \(U=Ae^{\lambda\psi}\) with
\(\lambda>\sup_t\|\partial_\nu P_{\mathrm r}\|_\infty\) fixed
in terms of \(R\). For \(\chi>0\), \(\rho\in L^2_tL^2_x\) and
the Neumann condition for \(\G[\rho]\) give
\(\partial_\nu P_\rho=\partial_\nu P_{\mathrm r}\) in the trace sense.
Thus for all \(\chi\geq0\),
\[
 B\cdot\nu=U(\lambda+\partial_\nu P_{\mathrm r})\geq0 .
\]
On the torus take \(U=A\). In either case \(cA\leq U\leq CA\),
so \(U\geq\rho_0\) for large \(A\).

\emph{The Green drift.}
A mass bound alone need not control \(\nabla\G[\rho]\) in \(L^\infty\).
We therefore split \(\rho=\rho_b+z\) at the comparison level \(U\), with
\(\rho_b=\min(\rho,U)\) and \(z=(\rho-U)_+\). Since
\[
 \diver B=\Delta U+\nabla U\cdot b+
              U\bigl(\Delta P_{\mathrm r}-\chi(\rho-\bar\rho)\bigr),
 \qquad \bar\rho=m(\rho)/|\Omega|,
\]
we can use the repulsive term \(-\chi U\rho\) on \(\{\rho>U\}\) to absorb
the drift generated by \(\rho_b\). For the excess \(z\), an \(L^1\)
estimate on the drift suffices to apply Gronwall's inequality.

For \(q>n\), elliptic regularity and interpolation give
\[
 \|\nabla\G[\rho_b]\|_\infty\leq C_q\|\rho_b\|_q
 \leq C_q\|\rho_b\|_1^{1/q}\|\rho_b\|_\infty^{1-1/q}
 \leq C_R A^{1-1/q}.
\]
For the excess, take a smooth vector field \(Y\) with
\(\|Y\|_\infty\leq1\), compactly supported in the domain or periodic
on the torus.
Symmetry, \cref{sec:kernel} and Sobolev embedding give
\[
 \left|\int\nabla\G[z]\cdot Y\right|
   =\left|\int z\,\G[\diver Y]\right|
   \leq\|z\|_1\|\G[\diver Y]\|_\infty
   \leq C_q\|z\|_1\|Y\|_q.
\]
Taking the supremum yields \(\|\nabla\G[z]\|_1\leq C\|z\|_1\).
When \(\chi=0\) neither estimate is needed.

On \(\{\rho>U\}\), the lower bound \(P_\rho\geq-C_R\) gives
\(f\leq-U(\log U-C_R)\) for large \(A\). Combining the estimates
above with \(|\nabla U|+|\Delta U|\leq CU\), we obtain
\[
 f+\diver B
 \leq U\bigl(C_R-\log U+C_R\chi A^{1-1/q}-\chi \rho\bigr)
       + C\chi U|\nabla\G[z]|.
\]
The constants are independent of \(A\). Since \(\rho>cA\) on
\(\{\rho>U\}\), the bracket is nonpositive for large fixed \(A\),
also when \(\chi=0\). By \eqref{eq:pos},
\(\|z(t)\|_1\leq C\chi A\int_0^t\|z(r)\|_1\,\dd r\).
Gronwall's inequality gives \(z=0\) with \(A\) independent of \(S\).

Boundedness and \eqref{eq:weighted} imply \(\nabla\rho,F\in L^2\).
Now \(P_\rho\) is bounded in \(C^1\), so \(f\) is bounded as well.
The weak equation gives \(\partial_t\rho\in L^2(0,S;(H^1)')\), and the Hilbert
space trace theorem gives \eqref{eq:weak-class}. The continuous
representative agrees at every time with the \(\HK\)-continuous limit.
\end{proof}

\subsection{Parabolic regularity and positivity}\label{sec:regularity}

\begin{lemma}[Uniform parabolic regularity]\label{lem:Holder}
Let \(\rho\) be a bounded nonnegative weak solution of \eqref{eq:weak-limit}
in the class \eqref{eq:weak-class} with admissible initial density.
For \(0<t_0\leq S\), put \(\delta=\min\{t_0/4,1\}\). Then
\[
 \sup_{t_0\leq s\leq S}
 \|\rho\|_{C^{2+\alpha,1+\alpha/2}(\Ocl\times[s-\delta,s])}\leq C_{t_0},
\]
where \(C_{t_0}\) depends only on \(t_0\), the domain, the coefficients
and an upper bound for \(\rho\). Moreover \(\min_{\Ocl}\rho(t)>0\) for all
\(0<t\leq S\).
\end{lemma}

\begin{proof}
Set \(P=P_\rho\) and \(v=e^P\rho\). The new variable has homogeneous
Neumann data, and \eqref{eq:kernel-flux} controls the resulting
\(P_t\) term by first spatial derivatives of \(v\). We successively
double the integrability exponent of \(\nabla v\) until we can apply
Schauder estimates. We then obtain strict positivity from the
maximum principle.

\emph{Changing variables at weak regularity.}
Elliptic regularity gives \(P\in L^\infty_tW^{2,q}_x\) for every
finite \(q>1\), so \(P,\nabla P\) are bounded.
For a smooth spatial test \(\zeta\), symmetry of \(W\) and
\eqref{eq:weak-limit} give, in time distributions,
\[
 \frac{\dd}{\dd t}\int P\zeta
 =\frac{\dd}{\dd t}\int \rho W[\zeta]
 =-\int F\cdot\nabla W[\zeta]+\int f W[\zeta].
\]
Here \(W[\zeta]\in H^1\) is admissible by \eqref{eq:weak-class}.
Thus \(P_t=W[\divN F+f]\in L^2_tH^1_x\) by \eqref{eq:kernel-flux}.

The function \(v\) is bounded and belongs to \(L^2_tH^1_x\).
For smooth \(\varphi\) supported away from the time endpoints,
\(e^P\varphi\) is admissible in \eqref{eq:weak-limit} by approximation
in \(H^1_tL^2_x\cap L^2_tH^1_x\), since \(\rho,F,f\in L^2\).
Using \(F=e^{-P}\nabla v\), \(e^Pf=-v\log v\) and the product
rule gives the weak equation
\begin{equation}\label{eq:linearized-PDE}
 v_t-\Delta v=H_v:=-\nabla P\cdot\nabla v+P_t v-v\log v,
 \qquad \partial_{\nu}v=0 .
\end{equation}
Here \(H_v\in L^2\), and the formula for \(P_t\) becomes
\begin{equation}\label{eq:potential-time}
 P_t=W\bigl[\divN(e^{-P}\nabla v)-e^{-P}v\log v\bigr].
\end{equation}

\emph{Uniform estimates on time strips.}
For \(s\in[t_0,S]\) write \(I_a=[s-a\delta,s]\) and
\(Q_a=\Ocl\times I_a\) for \(1\leq a\leq3\). Testing
\eqref{eq:weak-limit} by \(\rho\) gives
\[
 \tfrac12\frac{\dd}{\dd t}\|\rho\|_2^2+\tfrac12\|\nabla\rho\|_2^2
 \leq \tfrac12\|\rho\nabla P\|_2^2+\int \rho f\leq C .
\]
Integrating over \(I_3\) and using \(\nabla v=e^P F\) bounds
\(\|\nabla\rho\|_{L^2(Q_3)}+\|\nabla v\|_{L^2(Q_3)}\) independently
of \(s,S\).

\emph{Doubling the integrability exponent.}
Suppose \(\nabla v\in L^p(Q_a)\) for some \(p=2,4,8,\ldots\) and
\(2<a\leq3\). From \eqref{eq:potential-time}, \eqref{eq:kernel-flux}
and boundedness of \(v\log v\) we get
\[
 \|P_t\|_{L^p(I_a;W^{1,p})}+\|H_v\|_{L^p(Q_a)}
 \leq C_p\bigl(1+\|\nabla v\|_{L^p(Q_a)}\bigr).
\]
Choose \(2\leq b<a\) and a smooth time cutoff \(\vartheta\) vanishing
near \(s-a\delta\) and equal to one on \(I_b\). The heat equation for
\(\vartheta v\) has source \(\vartheta H_v+\vartheta'v\), zero initial
value and homogeneous Neumann data. By \cite[pp.~170--171]{Pruss02}
with pure Neumann data, or by periodic maximal regularity, it has a
\(W^{2,1}_p\) solution. Our choice of \(p\) avoids the excluded
exponents \(3/2\) and \(3\). Weak uniqueness identifies this solution
with \(\vartheta v\). In particular,
\[
 \|v\|_{W^{2,1}_p(Q_b)}
 \leq C_{p,a,b,\delta}\bigl(1+\|\nabla v\|_{L^p(Q_a)}\bigr).
\]

To improve the integrability of \(\nabla v\), put
\(b_N=\min\{|\nabla v|,N\}\). For almost every \(t\in I_b\) the
vector field \(b_N^{2p-2}\nabla v\) has zero normal trace. Since
\(|\nabla b_N|\leq |D^2v|\) on \(\{|\nabla v|<N\}\) and
\(\nabla b_N=0\) a.e. elsewhere, integration by parts gives
\[
 \begin{aligned}
 \int b_N^{2p}
 &\leq \int b_N^{2p-2}|\nabla v|^2
      =-\int v\,\diver\bigl(b_N^{2p-2}\nabla v\bigr)\\
 &\leq C_p\|v\|_\infty\int b_N^{2p-2}|D^2v|\\
 &\leq C_p\|v\|_\infty
       \left(\int b_N^{2p}\right)^{1-1/p}\|D^2v\|_p .
 \end{aligned}
\]
Divide, let \(N\uparrow\infty\), and take the \(L^p\) norm in time
of \(\|\nabla v(t)\|_{2p}^2\leq C_p\|v(t)\|_\infty\|D^2v(t)\|_p\).
This gives
\[
 \|\nabla v\|_{L^{2p}(Q_b)}^2
 \leq C_p\|v\|_{L^\infty(Q_b)}\|D^2v\|_{L^p(Q_b)} .
\]

Choose \(\eta\in(\alpha,1)\) and \(q=2^k\) with
\(1-(n+2)/q>\eta\). Apply the preceding estimates with \(p=2,4,\ldots,q\)
on successively smaller strips, taking \(a=3\) at the first step
and \(b=2\) at the last. The resulting \(W^{2,1}_q\) estimate and
parabolic embedding give
\[
 \|v\|_{W^{2,1}_q(Q_2)}
 +\|v\|_{C^{\eta,\eta/2}(Q_2)}
 +\|\nabla v\|_{C^{\eta,\eta/2}(Q_2)}\leq C_{t_0} .
\]

\emph{Schauder estimate.}
The bound on \(\nabla v\) and \eqref{eq:potential-time} give
\(\|P_t\|_{L^\infty(I_2;W^{1,q})}\leq C_{t_0}\).
Since \(W^{1,q}\subset C^\alpha\), \(P\) is Lipschitz in time in
the uniform norm and \(\rho=e^{-P}v\) is bounded in
\(C^{\eta,\eta/2}(Q_2)\). Choose \(\gamma<1\) with
\(\eta\gamma>\alpha\). Since \(z\log z\) is \(C^\gamma\) on bounded
nonnegative intervals, including at zero, both \(F=e^{-P}\nabla v\)
and \(f=-e^{-P}v\log v\) are bounded in \(C^{\alpha,\alpha/2}(Q_2)\).
Applying \eqref{eq:kernel-flux} to time differences in
\eqref{eq:potential-time}, we get, for \(t,t'\in I_2\),
\[
 \begin{aligned}
 \|P_t(t)-P_t(t')\|_{W^{1,q}}
 &\leq C_q\bigl(\|F(t)-F(t')\|_q+\|f(t)-f(t')\|_q\bigr)\\
 &\leq C_{t_0} |t-t'|^{\alpha/2}.
 \end{aligned}
\]
The drift is bounded in \(L^\infty(I_2;W^{1,q})\) and satisfies
\[
 \|\nabla P(t)-\nabla P(t')\|_\infty
 \leq C\|\rho(t)-\rho(t')\|_\infty\leq C_{t_0} |t-t'|^{\eta/2}.
\]
Thus \(P_t,\nabla P,H_v\) are uniformly bounded in
\(C^{\alpha,\alpha/2}(Q_2)\). Apply the Neumann Schauder theorem
\cite[Chapter~V]{Lieberman96} to \eqref{eq:linearized-PDE} with
a cutoff vanishing near \(s-2\delta\) and equal to one on \(I_1\).
Weak uniqueness again identifies the solution with the cutoff
times \(v\), yielding \(\|v\|_{C^{2+\alpha,1+\alpha/2}(Q_1)}\leq C_{t_0}\).

\emph{Returning to the density.}
Since \(v_t\) and \(P_t\) are bounded on \(Q_1\), \(\rho\) is Lipschitz
in time in the uniform norm. The regular part \(W_{\mathrm r}[\rho]\)
is therefore Lipschitz in time in \(C^{2,\alpha}\). For the Green
part, put \(\beta=\alpha/2\). Elliptic Schauder regularity and the
uniform \(C^1\) bound on \(\rho\) give, for \(t,t'\in I_1\),
\[
 \begin{aligned}
 \|\G[\rho(t)]-\G[\rho(t')]\|_{C^2}
 &\leq C\|\rho(t)-\rho(t')\|_{C^\beta}\\
 &\leq C_{t_0} \|\rho(t)-\rho(t')\|_\infty^{1-\beta}
 \leq C_{t_0} |t-t'|^{1-\beta}.
 \end{aligned}
\]
Since \(1-\beta>\alpha/2\), this controls the time seminorm of
\(D^2P\). The estimate for time differences of \(\nabla P\) now gives
Lipschitz continuity in time. The spatial \(C^\eta\) bound on \(\rho\)
gives a uniform \(C^{2,\alpha}\) bound on \(P\). Together with the
estimate for \(P_t\), these bounds yield
\[
 \|P\|_{C^{2+\alpha,1+\alpha/2}(Q_1)}
 +\|\rho\|_{C^{2+\alpha,1+\alpha/2}(Q_1)}\leq C_{t_0} .
\]
The constants are independent of a lower bound for the density.
The boundary condition \(\partial_\nu v=0\) gives the no-flux condition
for \(\rho\).

\emph{Positivity.}
On compact positive-time strips \(P_t\) and \(v\) are bounded, so
\(v_t-\Delta v+\nabla P\cdot\nabla v+Cv\geq0\) for sufficiently
large \(C\). The \(L^2\) trace and positive initial
mass ensure that \(v\) is nonzero at all sufficiently small positive
times. Starting at such an earlier time, the strong maximum principle
and the boundary point lemma \cite[Chapter~II]{Lieberman96}, with
\(\partial_\nu v=0\), give \(\min_{\Ocl}\rho(t)>0\) at each \(t>0\).
\end{proof}

If \(\rho_0\in C^{2,\alpha}\) is positive and satisfies the no-flux
condition at zero, the same proof gives classical regularity up to
zero. Indeed \(v_0=e^{P_{\rho_0}}\rho_0\) is in \(C^{2,\alpha}\)
with zero normal derivative. It is the strong \(L^2\) trace of \(v\)
by boundedness and \(L^2\) continuity of \(\rho,P\). Apply the heat
estimates to \(v-v_0\) with the additional source \(\Delta v_0\),
then use the Schauder theorem with compatible initial data.

\subsection{Uniqueness, continuation and compactness}\label{sec:continuation}

\emph{Stability in \(L^2\).}
For two bounded nonnegative weak solutions \(\rho_1,\rho_2\) in
\eqref{eq:weak-class}, put \(d=\rho_1-\rho_2\), \(y=\|d\|_2^2\),
\(P_i=V+W[\rho_i]\) and \(g(z)=-z\log z\). Then
\[
 \begin{aligned}
 F_1-F_2&=\nabla d+d\nabla P_1+\rho_2\nabla W[d],\\
 f_1-f_2&=g(\rho_1)-g(\rho_2)-dP_1-\rho_2 W[d].
 \end{aligned}
\]
The common upper bound on the densities controls \(\|P_1\|_{C^1}\),
and \(\|W[d]\|_{H^1}\leq C\|d\|_2\) by \eqref{eq:kernel-flux}.
Testing the difference equation by \(d\) and applying Young's
inequality to the drift terms gives
\[
 \tfrac12 y'+\tfrac12\|\nabla d\|_2^2
 \leq Cy+\int d\bigl(g(\rho_1)-g(\rho_2)\bigr) .
\]
By concavity and \(g(0)=0\) we have \(g(a)-g(b)\leq g(a-b)\) for
\(a\geq b\geq0\). Applying this pointwise with the larger density
first and then using Jensen's inequality, we obtain
\[
 \int d\bigl(g(\rho_1)-g(\rho_2)\bigr)
 \leq-\tfrac12\int d^2\log d^2
 \leq-\tfrac12 y\log\frac{y}{|\Omega|}.
\]
Hence \(y'\leq y\log(A/y)\) with \(A=|\Omega|e^{2C}\).
Solving the comparison equation \(Y'=Y\log(A/Y)\) for \(Y>0\)
by differentiating \(\log(A/Y)\) gives
\[
  y(t)\leq A\left(\frac{y(s)}{A}\right)^{e^{-(t-s)}}\qquad(s\leq t).
\]
Comparison with positive initial values tending to zero covers
\(y(s)=0\). By \(L^2\) continuity, the estimate holds at \(s=0\)
and gives uniqueness for bounded nonnegative weak solutions in
\eqref{eq:weak-class}.

\emph{Uniqueness with an \(L^1\) initial trace.}
Let \(u\geq0\) be a classical solution on \((0,S]\) with
\(u(t)\to\rho_0\) in \(L^1\) as \(t\downarrow0\).
Its mass is bounded, so we may fix \(U\geq\rho_0\) as in the proof of
\cref{prop:bound}. On \([s,t]\subset(0,S]\), the right side of
\eqref{eq:pos} acquires the term \(\|(u(s)-U)_+\|_1\).
The same estimates and Gronwall's inequality give
\[
 \|(u(t)-U)_+\|_1\leq e^{C(t-s)}\|(u(s)-U)_+\|_1
 \leq e^{C(t-s)}\|u(s)-\rho_0\|_1 .
\]
Since \(C\) and \(U\) are independent of \(s\), letting \(s\downarrow0\)
gives \(u\leq U\). Thus
\(\|u(s)-\rho_0\|_2^2\leq\|U\|_\infty\|u(s)-\rho_0\|_1\to0\).
For two such solutions, \(A\) in the stability estimate is now independent
of \(s\). Sending \(s\downarrow0\) proves uniqueness on their common interval.

\emph{Energy and mass at the initial trace.}
The solution \(\rho\) is continuous in \(L^2\) and bounded on \([0,S]\).
Since \(s\log s\) is continuous down to zero and \(W[\cdot]\) is bounded on \(L^2\), both
\(\F(\rho(t))\) and \(J(\rho(t))\) are continuous up to time zero.
Integrating \eqref{eq:EDI} and the mass law from positive times
and passing to the initial trace gives, for \(0\leq s\leq t\leq S\),
\begin{equation}\label{eq:trace-laws}
 \begin{aligned}
 \F(\rho(t))+\int_s^t\Diss(\rho(r))\,\dd r&=\F(\rho(s)),\\
 m(t)-m(s)&=-\int_s^t\!\int \rho(r)\,\xi_{\rho(r)}\,\dd r .
 \end{aligned}
\end{equation}
Thus \((-\nabla\xi_\rho,-\xi_\rho)\) has finite action on \([0,S]\),
so \eqref{eq:metric-speed-upper} gives absolute continuity in
\(\HK\) with square integrable speed. For \(r>0\),
\eqref{eq:exact-speed} and \cref{prop:slope} give
\[
 |\dot\rho(r)|_{\HK}^2
 =|\partial\F|_{\HK}^2(\rho(r))
 =\Diss(\rho(r)).
\]
Substitution in \eqref{eq:trace-laws} proves \eqref{eq:metric-ede}
for all \(0\leq s\leq t\leq S\).
In particular, \(\rho\) is a curve of maximal slope with respect to
the descending slope of \(\F\).

\emph{Continuation.}
Construction on \([0,T_{m(\rho_0)}]\) gives \eqref{eq:existence-time}.
By \cref{lem:window} we may restart from any positive-time slice of
mass at most \(M\) for a time \(T_M=1/[8C_0(1+M)]\). Compatibility
gives classical regularity up to the restart time, and uniqueness
on overlaps gives a maximal solution on \([0,T_{\max})\).
On each \([0,S]\) with \(S<T_{\max}\), a finite covering gives
the regularity in \cref{thm:jko}\textup{(i)} and absolute continuity in
\(\HK\). Identity \eqref{eq:metric-ede} follows by additivity. If
\(T_{\max}<\infty\) and the mass stays below \(M\), restarting
within \(T_M\) of \(T_{\max}\) contradicts maximality.

\begin{corollary}[Compactness from a mass bound]\label{cor:mass-compactness}
Let \(\rho\) be the maximal solution of \cref{thm:jko}.
If its mass remains bounded, then \(\rho\) is global and uniformly
bounded in \(L^\infty\). For every \(t_0>0\) the orbit on \([t_0,\infty)\)
is bounded away from zero, bounded in \(C^{2,\alpha}(\Ocl)\) and
precompact in \(C^{2,\beta}(\Ocl)\) for \(0<\beta<\alpha\).
The upper and regularity bounds are uniform for solutions with common
bounds on the mass and on \(\|\rho_0\|_\infty\).
\end{corollary}

\begin{proof}
On every finite interval the solution is bounded and satisfies
\eqref{eq:weak-limit}--\eqref{eq:weighted} with strong initial trace.
The comparison proof of \cref{prop:bound} therefore bounds \(\rho\)
uniformly in time in terms of the mass bound and \(\|\rho_0\|_\infty\).
Apply \cref{lem:Holder} and compact H\"older embedding.

For the lower bound write \(P=P_\rho\). Then \(\nabla P,\Delta P,P\)
are uniformly bounded since \(\Delta\G[\rho]=-\rho+\bar\rho\).
With \(\psi,\lambda\) as in the proof of \cref{prop:bound}, set
\(z=e^{\lambda\psi}\rho\), taking \(\psi=0\) on the torus. On a
bounded domain \(\partial_\nu z=(\lambda-\partial_\nu P)z>0\),
so spatial minima are interior. Direct substitution gives
\[
 \begin{aligned}
 z_t&=\Delta z+(\nabla P-2\lambda\nabla\psi)\cdot\nabla z
       +z(c-\log z),\\
 c&=\Delta P-P-\lambda(\Delta\psi+\nabla\psi\cdot\nabla P-\psi)
       +\lambda^2|\nabla\psi|^2 .
 \end{aligned}
\]
The spatial minimum \(\ell(t)=\min_{\Ocl}z(t)\) is locally Lipschitz
for \(t>0\). Evaluating at a minimizer and using \(c\geq-C\) gives
\[
 \ell'\geq\ell(-C-\log\ell)\quad\text{a.e.},\qquad
 \ell(t)\geq\min\{\ell(t_0),e^{-C}\}>0\quad(t\geq t_0).
\]
Since \(\psi\) is bounded, the lower bound transfers to \(\rho\).
\end{proof}

\subsection{Convergence of the scheme up to the maximal time}\label{sec:recovery}

\begin{proof}[Completion of the proof of \cref{thm:jko}]
Fix \(0<S<T_{\max}\), \(M>\sup_{[0,S]}m(\rho(t))\) and a partition
\(0=r_0<\cdots<r_J=S\) of mesh at most \(T_M\).
Take any sequence \(\tau\downarrow0\) and any choice of minimizers for each \(\tau\).
For \(k_j=\lceil r_j/\tau\rceil\) we have
\(k_{j+1}-k_j\leq\lceil T_M/\tau\rceil\).
Suppose \(\rho_\tau\to\rho\) uniformly in \(\HK\) through \(r_j\), as holds
for \(j=0\). By continuity of mass,
\(m(\rho^{k_j})\to m(\rho(r_j))<M\), so \cref{lem:window} bounds the
masses through step \(k_{j+1}\) for small \(\tau\). By \cref{sec:weak},
every subsequence has a further subsequence converging uniformly in
\(\HK\) on \([0,r_{j+1}]\) to a weak solution. By \cref{prop:bound,lem:Holder}
and uniqueness in \cref{sec:continuation}, the limit is \(\rho\).
Induction gives uniform \(\HK\) convergence on \([0,S]\) and a bound
\(m_i\leq R<L_\tau\) through step \(N_\tau\) for all small \(\tau\).

\emph{Variational interpolation.}
To recover the full action from \eqref{eq:min}, we use De Giorgi's
variational interpolation \cite[Section~3.2]{AGS08}. For \(1\leq i\leq N_\tau\), set
\[
 e_i(s)=\min_{w\in\mathcal S_\tau}\Phi_s(w\mid\rho^{i-1}),
 \qquad 0<s\leq\tau.
\]
For any minimizer \(w_s\), the argument of \cref{lem:window} applied
to \eqref{eq:radial} gives \(1+m(w_s)\leq2(1+m(\rho^{i-1}))\leq2(1+R)<L_\tau\)
for small \(\tau\). Comparison with \(\rho^{i-1}\), energy monotonicity and
\eqref{eq:low} give
\[
 \HK^2(w_s,\rho^{i-1})\leq2s\bigl(\F(\rho^{i-1})-\F(w_s)\bigr)\leq C_Rs.
\]
Hence \(e_i(0+)=\F(\rho^{i-1})\) by lower semicontinuity and comparison.
Since \(\HK^2(w,\rho^{i-1})\leq4(L_\tau+m_{i-1})\) on
\(\mathcal S_\tau\) by \eqref{eq:LET}, comparing minimizers at two step
sizes shows that \(e_i\) is Lipschitz in \(1/(2s)\) for \(0<s\leq\tau\).
At every differentiability point \(0<s<\tau\), the objective with
\(w_s\) held fixed touches \(e_i\) from above. By \eqref{eq:exact},
\[
 -2e_i'(s)=\frac{\HK^2(w_s,\rho^{i-1})}{s^2}=\Diss(w_s)
\]
for every such minimizer. Since
\(e_i(\tau)=\F(\rho^i)+\tfrac{\tau}{2}\Diss(\rho^i)\) by \eqref{eq:exact},
integrating on \([\varepsilon,\tau]\) and letting \(\varepsilon\downarrow0\)
gives
\begin{equation}\label{eq:ddi}
 \F(\rho^{i-1})-\F(\rho^i)
 =\frac{\tau}{2}\left(\Diss(\rho^i)+A_i\right),\qquad
 A_i=\frac{1}{\tau}\int_0^\tau -2e_i'(s)\,\dd s .
\end{equation}

\emph{Lower semicontinuity along the steps.}
Suppose positive Lipschitz densities \(w_j\) of bounded mass converge
in \(\HK\) to a positive classical profile \(w\). We claim that
\(\liminf_j\Diss(w_j)\geq\Diss(w)\). Along a subsequence realizing
a finite lower limit, \eqref{eq:fish} bounds \(\sqrt{w_j}\) in
\(H^1\). Narrow convergence identifies the strong \(L^2\) limit
as \(\sqrt w\). Treating the logarithmic and Green terms as in
\cref{sec:weak} gives
\[
 Z(w_j)\longrightarrow Z(w)\quad\text{against smooth tests},\qquad
 Z(w):=(\nabla w+w\nabla P_w,w\xi_w).
\]
By density of smooth fields in weighted \(L^2\), we have
\[
 \Diss(w)=\sup_{\Theta\in C^\infty(\Ocl;\R^{n+1})}
 \left\{2\int\Theta\cdot Z(w)-\int w|\Theta|^2\right\}.
\]
Applying the same formula at \(w_j\) and passing to the limit for
each fixed \(\Theta\) proves the claim.

Fix \(0<t\leq S\) and \(i=\lceil t/\tau\rceil\). Both \(\rho^i\) and
\(w_s\) converge in \(\HK\) to \(\rho(t)\), uniformly over
\(0<s\leq \tau\) and all minimizers, by uniform convergence of the
scheme and the bound on \(\HK(w_s,\rho^{i-1})\). Thus
\[
 \liminf_{\tau\downarrow0}\Diss(\rho^i)\geq\Diss(\rho(t)),
 \qquad
 \liminf_{\tau\downarrow0}A_i\geq\Diss(\rho(t)).
\]
For the second bound, \(A_i\) dominates the infimum of \(\Diss(w_s)\)
over all \(0<s\leq\tau\) and all corresponding minimizers. Applying
the claim to a sequence approaching this infimum avoids any measurable
selection.

\emph{Recovery of the action and energy.}
Summing \eqref{eq:ddi} through \(N=\lceil t/\tau\rceil\) gives
\[
 \F(\rho^N)+\tfrac12\sum_{i=1}^N \tau\Diss(\rho^i)
           +\tfrac12\sum_{i=1}^N \tau A_i=\F(\rho_0).
\]
By lower semicontinuity the first term has lower limit at least
\(\F(\rho(t))\). Each remaining term has lower limit at least
\(\tfrac12\int_0^t\Diss(\rho(r))\,\dd r\) by Fatou's lemma applied
to the piecewise constant functions on \((0,t)\), dropping any
nonnegative contribution after \(t\). These bounds sum to
\(\F(\rho_0)\) by \eqref{eq:trace-laws}, so each term converges to
its bound. In particular, \eqref{eq:exact} and \eqref{eq:exact-speed}
give
\[
 \sum_{i=1}^N\frac{d_i^2}{\tau}
   =\sum_{i=1}^N \tau\Diss(\rho^i)
   \longrightarrow\int_0^t |\dot\rho(r)|_{\HK}^2\,\dd r
   =\F(\rho_0)-\F(\rho(t)).
\]
Taking \(t=S\) proves \eqref{eq:jko-action}.

The nonincreasing energy functions converge uniformly because the limit
is continuous. For any \(t_\tau\to t\) in \([0,S]\), \(\rho_\tau(t_\tau)\) now
converges narrowly and in energy to \(\rho(t)\). The midpoint argument
\eqref{eq:midpoint} gives strong \(L^1\) convergence. By continuity
of \(\rho\) in \(L^1\) and compactness of the time interval this proves
\eqref{eq:jko-conv}. Since the argument applies to every sequence
\(\tau\downarrow0\) with arbitrary minimizers, both limits are uniform
over these choices and \(\tau_S\) can be chosen independently of them.
The unrestricted assertion follows from
\cref{lem:unrestricted}.
\end{proof}

\begin{remark}[Strong convergence of the dissipative terms]
For \(Y(w)=\sqrt w\,(\nabla\xi_w,\xi_w)\) we also have
\(Y(\rho_\tau)\to Y(\rho)\) strongly in \(L^2((0,S)\times\Omega;\R^{n+1})\).
Indeed, \eqref{eq:descent} and \eqref{eq:jko-action} give
\(\limsup_{\tau\downarrow0}\|Y(\rho_\tau)\|_{L^2}\leq\|Y(\rho)\|_{L^2}\).
If \(Y_0\) is a weak limit along a subsequence, strong convergence
of \(\sqrt{\rho_\tau}\) in \(L^2\) and convergence of the flux and reaction
terms in \cref{sec:weak} give \(\sqrt\rho\,Y_0=\sqrt\rho\,Y(\rho)\).
Since \(\rho(t)>0\) for \(t>0\), this identifies \(Y_0\).
The norm bound then gives strong convergence and hence
\(\Diss(\rho_\tau)\to\Diss(\rho)\) in \(L^1(0,S)\).
\end{remark}

\section{Mass control and finite-time blow-up}\label{sec:global}

Let \(\rho\) be the maximal solution of \cref{thm:jko} and write
\(m(t)=m(\rho(t))\). Bounded mass permits continuation by
\cref{cor:mass-compactness}. We use the mass balance to detect
blow-up and quantify both the growth of \(m\) and the motion of
the probability density \(\rho/m\) near the maximal time.
We conclude with a bound on the initial mass that guarantees global
existence even when \(W\) is not copositive.

\subsection{The mass--energy identity}\label{sec:mass-energy}

On each compact interval before \(T_{\max}\), the discrete mass
balance \eqref{eq:discrete-mass} holds with equality for small \(\tau\).
The corrections \(d_i^2/4\) sum to \(O(\tau)\) by \eqref{eq:jko-action}.
In continuous time, \eqref{eq:positive-mass-law} gives
\[
 m'=-\int_\Omega\rho(\log\rho+V)\,\dd x-Q_W(\rho)
    =2\bigl(J(\rho)-\F(\rho)\bigr).
\]
Thus the interaction cancels in \(\F+\tfrac12 m'\), leaving the
functional \(J\) of \eqref{eq:J} with minimum \(B_V\).

At fixed normalized density the interaction energy scales quadratically
with the mass. This suggests tracking the normalized energy deficit
and the distance from zero, defined by
\begin{equation}\label{eq:normalized-deficit}
 R(t)=\frac{B_V-\F(\rho(t))}{m(t)^2},\qquad
 r(t)=\HK(\rho(t),0)=2\sqrt{m(t)}.
\end{equation}
Two quantities determine \(R'\). One is the excess of the dissipation
over the squared radial speed \((r')^2\). The other is the entropy
relative to the minimizer of \(J\).

\begin{lemma}[Mass and energy]\label{lem:mass-energy}
Let \(\sigma_V=e^{1-V}\) and \(M_V=\int_\Omega\sigma_V\,\dd x\).
For any density \(\rho\) of positive mass \(m\) and finite entropy,
define
\[
 \mathcal H_V(\rho)=\int_\Omega\sigma_V H(\rho/\sigma_V)\,\dd x,
 \qquad H(s)=s\log s-s+1.
\]
Then \(2(J(\rho)-B_V)=\mathcal H_V(\rho)\), and
\begin{equation}\label{eq:J-lower}
  J(\rho)\geq |\Omega|+\frac m2\left(\log\frac{m}{M_V}-1\right)\geq B_V.
\end{equation}
Equality \(J(\rho)=B_V\) holds exactly at \(\rho=\sigma_V\).
Along the solution, for \(0<t<T_{\max}\),
\begin{align}
 m'&=2Rm^2+\mathcal H_V(\rho),\qquad
 -\frac{\dd}{\dd t}\F(\rho)=\Diss(\rho)\geq (r')^2=\frac{(m')^2}{m},
 \label{eq:mass-energy-identity}\\
 R'&=\frac{\Diss(\rho)-(r')^2}{m^2}
      +\frac{m'\mathcal H_V(\rho)}{m^3}.
 \label{eq:deficit-derivative}
\end{align}
In particular, both terms in \eqref{eq:deficit-derivative} are
nonnegative whenever \(m'\geq0\).
\end{lemma}

\begin{proof}
Expanding \(H\) gives \(2(J(\rho)-B_V)=\mathcal H_V(\rho)\).
Since \(H\geq0\) with equality only at \(1\), the unique minimizer
of \(J\) is \(\sigma_V\). Jensen's inequality with respect to
\(\sigma_V\,\dd x/M_V\) gives the sharper bound at fixed mass,
\[
 \mathcal H_V(\rho)\geq M_V H(m/M_V)
    =m\bigl(\log(m/M_V)-1\bigr)+M_V\geq0 .
\]
This proves \eqref{eq:J-lower}. The mass balance now reads
\[
 m'=2(B_V-\F(\rho))+2(J(\rho)-B_V)=2Rm^2+\mathcal H_V(\rho).
\]

The mean reaction rate determines the radial speed. Indeed,
\[
 \bar\xi_\rho:=\frac1m\int_\Omega\rho\xi_\rho\,\dd x,\qquad
 m'=-m\bar\xi_\rho,\qquad
 r'=\frac{m'}{\sqrt m}=-\sqrt m\,\bar\xi_\rho .
\]
Subtracting the squared radial speed from the dissipation in
\eqref{eq:EDI} leaves
\begin{equation}\label{eq:excess-dissipation}
 \Diss(\rho)-(r')^2
 =\int_\Omega\rho\bigl(|\nabla\xi_\rho|^2+
                        |\xi_\rho-\bar\xi_\rho|^2\bigr)\,\dd x\geq0 .
\end{equation}
Finally, differentiating \eqref{eq:normalized-deficit} gives
\begin{align*}
 R'&=\frac{\Diss(\rho)}{m^2}-\frac{2Rm'}{m}\\
   &=\frac{\Diss(\rho)-(r')^2}{m^2}
      +\frac{m'(m'-2Rm^2)}{m^3}.
\end{align*}
Substituting the mass balance proves \eqref{eq:deficit-derivative}.
\end{proof}

\begin{proposition}[Low energy forces finite-time blow-up]
\label{prop:low-energy-blowup}
If \(\F(\rho(t_*))<B_V\) at a time \(0\leq t_*<T_{\max}\), then
\begin{equation}\label{eq:blowup-time-bound}
  T_{\max}\leq t_*+\frac{m(t_*)}{2(B_V-\F(\rho(t_*)))}.
\end{equation}
Moreover, \(m(t)\to\infty\) as \(t\uparrow T_{\max}\).
\end{proposition}

\begin{proof}
By energy monotonicity, \(R(t)>0\) for \(t\geq t_*\).
Thus \(m'>0\) by \eqref{eq:mass-energy-identity} and \(R'\geq0\)
by \eqref{eq:deficit-derivative} for \(t>t_*\). It follows that
\[
  -\left(\frac1m\right)'=\frac{m'}{m^2}\geq2R(t)\geq2R(t_*),
  \qquad t_*<t<T_{\max}.
\]
Integration gives \eqref{eq:blowup-time-bound}, also for \(t_*=0\)
by continuity of mass and energy in \eqref{eq:trace-laws}. The
increasing mass must tend to infinity, since a finite limit would
permit continuation by \cref{cor:mass-compactness}.
\end{proof}

To estimate the time to blow-up, we restart the flow at time \(t\).
If \(\F(\rho(t))<B_V\), then \cref{thm:jko,prop:low-energy-blowup} give
\begin{equation}\label{eq:time-to-blowup}
 \frac{1}{8C_0(1+m(t))}
 \leq T_{\max}-t
 \leq \frac{m(t)}{2(B_V-\F(\rho(t)))}
 =\frac{1}{2R(t)m(t)} .
\end{equation}
Since \(R\) stays above a positive constant from that time on, both
bounds have order \(1/m(t)\) near blow-up.

\begin{proposition}[Equivalent criteria for global existence]
\label{prop:mass-energy-alternative}
The following conditions are equivalent.
\begin{enumerate}[label=\textup{(\roman*)},beginpenalty=10000,midpenalty=10000]
\item \(T_{\max}=\infty\).
\item \(\sup_{0\leq t<T_{\max}}m(t)<\infty\).
\item \(\inf_{0\leq t<T_{\max}}\F(\rho(t))>-\infty\).
\item \(\F(\rho(t))\geq B_V\) for \(0\leq t<T_{\max}\).
\end{enumerate}
\end{proposition}

\begin{proof}
Bounded mass implies global existence by \cref{cor:mass-compactness}.
Global existence in turn keeps the energy at or above \(B_V\) by
\cref{prop:low-energy-blowup}. To complete the equivalence, we show that
unbounded mass forces the energy to tend to \(-\infty\). From
\(m'=2(J(\rho)-\F(\rho))\), \eqref{eq:J-lower} and energy monotonicity
we obtain
\[
  m'\geq m\bigl(\log(m/M_V)-1\bigr)+2|\Omega|-2\F(\rho_0).
\]
In particular \(m'\geq m\) once \(m\) exceeds a sufficiently large
fixed level. From then on, \(m\) remains above the level and is
increasing. Since its supremum is infinite, \(m(t)\to\infty\)
as \(t\uparrow T_{\max}\). On this last interval,
\eqref{eq:mass-energy-identity} gives
\[
 -\frac{\dd}{\dd t}\F(\rho(t))
 \geq\frac{(m'(t))^2}{m(t)}\geq m'(t).
\]
Thus \(\F(\rho(t))\to-\infty\), and \cref{prop:low-energy-blowup}
forces \(T_{\max}<\infty\).
\end{proof}

\subsection{Exact blow-up asymptotics}

We first determine the leading constant in \eqref{eq:time-to-blowup}.
The entropy term in \eqref{eq:deficit-derivative} controls the error
in replacing \(-(1/m)'\) by \(2R\). The other term will control the
motion of the solution in \(\HK\).

\begin{proposition}[Exact mass and energy blow-up asymptotics]
\label{prop:exact-blowup-asymptotics}
If \(T=T_{\max}<\infty\), there is \(\Lambda>0\) such that
\[
  m(t)\sim\frac{\Lambda}{T-t},\qquad
  \F(\rho(t))\sim-\frac{\Lambda}{2(T-t)^2}.
\]
Moreover, \(\Lambda\|W_-\|_\infty\geq1\).
\end{proposition}

\begin{proof}
By \cref{prop:mass-energy-alternative,prop:low-energy-blowup},
the energy lies below \(B_V\) from some time \(t_*<T\) onward and
\(m(t)\to\infty\) as \(t\uparrow T\). On this interval \(R\) is
positive and nondecreasing. By \eqref{eq:low},
\[
 R(t)\leq \tfrac12\|W_-\|_\infty+
 \frac{B_V-|\Omega|+\int_\Omega e^{-V}\,\dd x}{m(t)^2}.
\]
Consequently \(R(t)\) has a limit \(R_\infty\) satisfying
\(0<R_\infty\leq\tfrac12\|W_-\|_\infty\).

The second term in \eqref{eq:deficit-derivative} and the inequality
\(m'\geq2Rm^2\) give
\[
 R'\geq\frac{m'\mathcal H_V(\rho)}{m^3}
    \geq\frac{2R\mathcal H_V(\rho)}{m}.
\]
Using the mass balance once more, we find
\[
 0\leq -\left(\frac1m\right)'-2R
   =\frac{\mathcal H_V(\rho)}{m^2}
   \leq\frac{1}{2m}(\log R)' .
\]
Integrate from \(t\) to \(T\) and use the monotonicity of \(m\) to get
\[
 0\leq 1-2m(t)\int_t^T R(s)\,\dd s
   \leq\tfrac12\log\frac{R_\infty}{R(t)}\longrightarrow0 .
\]
The average of \(R\) on \([t,T)\) tends to \(R_\infty\), so
\(m(t)(T-t)\to\Lambda:=(2R_\infty)^{-1}\geq\|W_-\|_\infty^{-1}\).
Since \(\F(\rho(t))/m(t)^2\to-R_\infty\), it follows that
\((T-t)^2\F(\rho(t))\to-\Lambda^2 R_\infty=-\Lambda/2\).
\end{proof}

This proves \cref{thm:intro-main}\textup{(i)}.
To see why \(B_V\) is the largest kernel-independent threshold, take
\(W\equiv-1/M_V\) and \(\rho=\sigma_V\).
Here \(W[\rho]=-1\) and \(\log\rho+V=1\), so \(\xi_\rho=0\).
This admissible stationary solution has energy \(J(\rho)=B_V\),
which rules out every larger threshold.

\subsection{Distance from zero and motion of the normalized density}
\label{sec:blowup-geometry}

The distance to the zero measure depends only on the mass.
We first compare this distance with the length of the full trajectory.
We then divide out the mass to isolate changes in the spatial
distribution.

\begin{corollary}[Length up to blow-up]\label{cor:length-blowup}
If \(T=T_{\max}<\infty\), the accumulated length satisfies
\[
 \operatorname{Length}_{\HK}(\rho|_{[0,t]})
 \sim \HK(\rho(t),0)=2\sqrt{m(t)}
 \sim 2\sqrt{\frac{\Lambda}{T-t}}
 \qquad(t\uparrow T).
\]
\end{corollary}

\begin{proof}
Once the energy is below \(B_V\), we have
\(\sqrt{\Diss(\rho)}\geq r'=m'/\sqrt m\geq2Rm^{3/2}>0\).
The first term in \eqref{eq:deficit-derivative} therefore gives
\[
 0\leq\sqrt{\Diss(\rho)}-r'
    \leq\frac{m^2R'}{\sqrt{\Diss(\rho)}+r'}
    \leq\tfrac18r(\log R)' .
\]
Write \(L(t)\) for the accumulated length. For fixed \(s<t<T\) in
this range, \eqref{eq:exact-speed} and monotonicity of \(r\) give
\[
 0\leq L(t)-L(s)-r(t)+r(s)
 \leq \tfrac18 r(t)\log(R(t)/R(s)).
\]
Divide by \(r(t)\), let \(t\uparrow T\), then \(s\uparrow T\), and
use \(0<R_\infty<\infty\).
\end{proof}

The next estimate quantifies how little the normalized density
moves during a fixed relative increase in mass. We measure its
length in the same conic \(\HK\) distance as above.

\begin{corollary}[Motion of the normalized density near blow-up]
\label{cor:normalized-length}
Suppose \(T=T_{\max}<\infty\) and set \(p(t)=\rho(t)/m(t)\).
For \(0\leq s<t<T\) with \(R(s)>0\),
\begin{equation}\label{eq:normalized-length}
 \operatorname{Length}_{\HK}\bigl(p|_{[s,t]}\bigr)^2
 \leq \frac12\log\frac{m(t)}{m(s)}\log\frac{R(t)}{R(s)} .
\end{equation}
In particular, for every fixed \(A>1\),
\[
 \lim_{s\uparrow T}\ 
 \sup_{\substack{s\leq t<T\\ m(t)\leq A m(s)}}
 \operatorname{Length}_{\HK}\bigl(p|_{[s,t]}\bigr)=0 .
\]
\end{corollary}

\begin{proof}
Take \(s>0\) first. Dividing \eqref{eq:intro-flow} by \(m\) and
using \(m'/m=-\bar\xi_\rho\) removes the mean reaction rate,
\[
 \partial_t p
   =\diver(p\nabla\xi_\rho)-p(\xi_\rho-\bar\xi_\rho),
 \qquad
 \bar\xi_\rho=\int_\Omega p\xi_\rho\,\dd x .
\]
The flux still has zero normal component. By
\eqref{eq:metric-speed-upper} and \eqref{eq:excess-dissipation},
\(p\) is absolutely continuous on \([s,t]\) and for almost every
time in this interval
\[
 |\dot p|_{\HK}^2
 \leq \int_\Omega p\bigl(|\nabla\xi_\rho|^2+
                 |\xi_\rho-\bar\xi_\rho|^2\bigr)\,\dd x
 =\frac{\Diss(\rho)-(r')^2}{m}.
\]

Since \(m'\geq2Rm^2>0\), we can measure time by the increase in
\(\log m\). Cauchy--Schwarz with weight \(m'/m\) gives
\begin{align*}
 \operatorname{Length}_{\HK}\bigl(p|_{[s,t]}\bigr)^2
 &\leq \left(\int_s^t\frac{m'}{m}\,\dd u\right)
        \left(\int_s^t\frac{m}{m'}|\dot p|_{\HK}^2\,\dd u\right)\\
 &\leq \log\frac{m(t)}{m(s)}
       \int_s^t \frac{\Diss(\rho)-(r')^2}{m'}\,\dd u .
\end{align*}
The first term of \eqref{eq:deficit-derivative} controls the last
integrand,
\[
 0\leq\frac{\Diss(\rho)-(r')^2}{m'}
 \leq\frac{m^2R'}{m'}
 \leq\frac{R'}{2R}.
\]
Integration proves \eqref{eq:normalized-length}. If \(R(0)>0\),
the estimate extends to \(s=0\) by continuity of \(m,R\) and
\(\HK\)-continuity of \(p\) at the initial trace.
Finally, when \(m(t)\leq A m(s)\) the right side of
\eqref{eq:normalized-length} is at most
\[
 \frac12\log A\,\log\frac{R_\infty}{R(s)}
 \longrightarrow0\qquad(s\uparrow T).
 \qedhere
\]
\end{proof}

For example, the length traveled by \(p\) between the times when
the mass reaches \(M\) and \(2M\) tends to zero as \(M\to\infty\).
The bound is local in \(\log m\). It leaves open whether the normalized
density has a unique limit at blow-up.

\subsection{A mass criterion for global existence}\label{sec:mass-criterion}

\Cref{prop:mass-energy-alternative} characterizes global existence
in terms of the mass along the trajectory. We now give a sufficient
condition on the initial mass that also keeps the constraint in
\eqref{eq:jko} inactive at every step. Recall that
\(\sigma_V=e^{1-V}\) and \(M_V=\int_\Omega\sigma_V\,\dd x\).

\begin{proposition}[A mass barrier for the flow and the scheme]\label{prop:mass-barrier}
Suppose \(Q_W(g)\geq-a\,m(g)^2\) for some \(a\geq0\) and every
nonnegative \(g\in L^1(\Omega)\). Let \(\overline m>0\) satisfy
\begin{equation}\label{eq:mass-barrier-condition}
 1+\log(\overline m/M_V)-a\overline m\geq0 .
\end{equation}
Then every admissible \(\rho_0\) with \(m(\rho_0)\leq\overline m\)
generates a global solution satisfying \(m(t)\leq\overline m\) for
all \(t\geq0\). There exists \(\tau_0>0\) such that for every
\(0<\tau<\tau_0\) and every choice of minimizers in \eqref{eq:jko},
\(m_i\leq\overline m<L_\tau\) for all \(i\geq1\).

Condition \eqref{eq:mass-barrier-condition} admits a positive
\(\overline m\) if and only if \(aM_V\leq1\). For \(0<aM_V\leq1\),
the largest such \(\overline m\) is the upper root \(m_+\) of
\(1+\log(m/M_V)=am\). When \(aM_V=1\), the two roots coincide at
\(m_+=M_V\).
\end{proposition}

\begin{proof}
For a density \(g\) of mass \(m>0\) and finite entropy, the weighted
Jensen estimate \eqref{eq:J-lower} gives
\[
 \int_\Omega g(\log g+V)\,\dd x
 =2\bigl(J(g)-|\Omega|\bigr)+2m
 \geq m\bigl(1+\log(m/M_V)\bigr).
\]
Equality holds exactly for \(g=(m/M_V)\sigma_V\).
Combining this estimate and the bound on \(Q_W\) with
\eqref{eq:positive-mass-law} and \eqref{eq:radial} yields
\[
 m'\leq f(m),\qquad
 m_i-m_{i-1}+\tfrac14 d_i^2\leq\tau f(m_i),
\]
where \(f(m)=m\bigl(am-1-\log(m/M_V)\bigr)\) for \(m>0\) and \(f(0)=0\).
Since \(f(\overline m)\leq0\) and \(m\) is absolutely continuous up to
time zero by \eqref{eq:trace-laws}, comparison with the constant
supersolution \(\overline m\) gives \(m(t)\leq\overline m\).
Global existence follows from \cref{prop:mass-energy-alternative}.

The discrete inequality holds even at the constraint. Choose \(\tau\)
small enough that \(L_\tau>\overline m\). If
\(m_{i-1}\leq\overline m<m_i\), then \(f'\leq C+2aL_\tau\) on
\([\overline m,L_\tau]\), so
\[
 0<m_i-\overline m\leq\tau\bigl(f(m_i)-f(\overline m)\bigr)
 \leq\tau(C+2aL_\tau)(m_i-\overline m).
\]
Since \(\tau L_\tau\to0\), this is impossible for all sufficiently
small \(\tau\), independently of \(i\). Induction gives the claim.

For \(a=0\), \eqref{eq:mass-barrier-condition} reduces to
\(\overline m\geq M_V/e\). For \(a>0\), the left side of
\eqref{eq:mass-barrier-condition} is strictly concave in \(\overline m\),
tends to \(-\infty\) at both ends of \((0,\infty)\) and attains its
maximum \(-\log(aM_V)\) at \(1/a\). This proves the remaining assertions.
\end{proof}

\emph{Sharpness.}
Suppose \(a>0\) and the lower bound in \cref{prop:mass-barrier}
is attained at \(\sigma_V\), so \(Q_W(\sigma_V)=-aM_V^2\).
This holds for \(W\equiv-a\) with arbitrary \(V\), and for
\(W=\chi\G-a\) when \(V=0\). For each \(h\in L^\infty\), the density
\(g=\sigma_V+t h\) is positive for small \(|t|\). Differentiating
\(Q_W(g)+a\,m(g)^2\) at its minimum \(t=0\) gives
\(\int_\Omega h(W[\sigma_V]+aM_V)\,\dd x=0\). Thus
\(W[\sigma_V]=-aM_V\). On the ray \(\rho=(m/M_V)\sigma_V\),
the first variation \(\xi_\rho=1+\log(m/M_V)-am\) is spatially
constant. The ray is invariant, and \eqref{eq:intro-flow} reduces to
\[
 m'=m\bigl(am-1-\log(m/M_V)\bigr).
\]

If \(0<aM_V\leq1\), the right side is positive above \(m_+\) and
asymptotic to \(am^2\) at infinity. Hence for every \(m_0>m_+\)
the initial density \((m_0/M_V)\sigma_V\) gives finite-time blow-up.
By \cref{prop:mass-barrier}, \(m_+\) is therefore the largest mass
bound guaranteeing global existence for all admissible data.
It equals \(m_2\) in the opening example. If \(aM_V>1\), the right
side is positive for every \(m>0\), so the same ray gives blow-up
at every positive initial mass.

\section{Local gradient inequalities and global convergence}\label{sec:LS}

By \cref{prop:mass-energy-alternative,cor:mass-compactness}, every
global solution of \cref{thm:jko} has uniform positive lower and upper
bounds and a precompact orbit in \(L^\infty\) on each interval
\([t_0,\infty)\), \(t_0>0\). In \cref{sec:convergence} we bound
the remaining length by a power of the energy gap. The local inequality
we need involves only the reaction dissipation and holds under weaker
assumptions on \(V,W\).

\begin{theorem}[Reaction dissipation and gradient exponents]
\label{thm:intro-local}
Let \(V\in L^\infty(\Omega)\) and let \(W\) be a measurable symmetric
kernel with uniformly integrable rows,
\begin{equation}\label{eq:kernel-tail}
 \lim_{R\to\infty}\operatorname*{ess\,sup}_{x\in\Omega}
   \int_{\{|W(x,\cdot)|>R\}} |W(x,y)|\,\dd y=0 .
\end{equation}
Let \(\rho_*\in L^\infty(\Omega)\) be positive almost everywhere
and satisfy \(\xi_{\rho_*}=0\). Then \(\rho_*\) is bounded away from zero.
Set \(Lf=f+W[\rho_*f]\) on \(L^2(\Omega,\rho_*\,\dd x)\).
\begin{enumerate}[label=\textup{(\roman*)},itemsep=4pt]
\item \textup{Reaction dissipation.}
There exist \(c>0\), \(\sigma\in(0,1)\), and \(\theta\in[1/2,1)\)
such that if \(\|\rho/\rho_*-1\|_\infty\leq\sigma\), then
\begin{equation}\label{eq:intro-reaction-LS}
  \left(\int_\Omega \rho\,\xi_\rho^2\,\dd x\right)^{1/2}
  \geq c|\F(\rho)-\F(\rho_*)|^\theta.
\end{equation}
With \(\Diss(\rho)=+\infty\) for \(\xi_\rho\notin H^1\), this implies
\begin{equation}\label{eq:intro-HK-LS}
  \sqrt{\Diss(\rho)}\geq c|\F(\rho)-\F(\rho_*)|^\theta.
\end{equation}

\item \textup{Morse--Bott criterion.}
The exponent \(1/2\) is admissible in \eqref{eq:intro-reaction-LS}
exactly when \(\rho_*\) is Morse--Bott in the following sense.
The nearby densities with \(\xi_\rho=0\) contain a \(C^1\) submanifold
of \(L^\infty\) through \(\rho_*\) of dimension \(\dim\Ker L\).

\item \textup{Equivalence of exponents.}
If \(\Ker L\subset H^1\), as is the case for the kernels in
\cref{thm:jko}, then \eqref{eq:intro-reaction-LS} and
\eqref{eq:intro-HK-LS} admit the same exponents \(\theta\in[1/2,1)\).
\end{enumerate}
\end{theorem}

We use Onsager potentials to reduce the energy to a finite-dimensional
manifold on which \(\xi_\rho\in\Ker L\). If \(\Ker L\subset H^1\),
equivalence of norms on \(\Ker L\) gives
\(\|\nabla\xi_\rho\|_2\leq C\|\xi_\rho\|_2\) there, allowing us to
compare the two dissipation inequalities.

\subsection{The Onsager potential and the linearized gradient}\label{sec:chart}

For a symmetric kernel \(A\), set
\(\|A\|_{\mathrm S}=\esssup_{x\in\Omega}\int_\Omega|A(x,y)|\,\dd y\).
Schur's test gives \(\|A[f]\|_p\leq\|A\|_{\mathrm S}\|f\|_p\)
for \(p=1,2,\infty\). Since \eqref{eq:kernel-tail} gives
\(\|W\|_{\mathrm S}<\infty\), stationarity implies
\(\|\log\rho_*\|_\infty\leq\|V\|_\infty+\|W\|_{\mathrm S}\|\rho_*\|_\infty\),
so \(\rho_*\) is bounded away from zero.

Write \(\Kstar=\mathbb K_{\rho_*}\). The lower bound on \(\rho_*\)
makes the weak form in \cref{sec:action} coercive on \(H^1\), so
\(\Kstar:H^1\to(H^1)'\) is an isomorphism by Lax--Milgram.
We use the affine chart
\[
 \rho_\phi=\rho_*+\Kstar\phi .
\]
At \(\rho_*\) the pair \((\nabla\phi,\phi)\) generates the variation
\(\Kstar\phi\). When \(\Kstar\phi\in L^2\), pure reaction at rate
\(\Kstar\phi/\rho_*\) produces the same variation. Its action is
the squared norm \(\|\phi\|_{\Hstar}^2=\ip{\phi}{\phi}\) on the Hilbert space
\[
 \Hstar:=\{\phi\in H^1:\Kstar\phi\in L^2\},\qquad
 \ip{\phi}{\eta}:=\int_\Omega
    \frac{(\Kstar\phi)(\Kstar\eta)}{\rho_*}\,\dd x .
\]
Thus \(\Kstar\) maps \(\Hstar\) isometrically onto
\(L^2(\Omega,\rho_*^{-1}\,\dd x)\). For the chart we take
\[
 X:=\{\phi\in\Hstar:\Kstar\phi\in L^\infty\},\qquad
 \|\phi\|_X:=\|\Kstar\phi/\rho_*\|_\infty=\|\rho_\phi/\rho_*-1\|_\infty .
\]
Here \(X\) is a Banach space continuously and densely embedded in
\(\Hstar\). The chart maps its open unit ball bijectively onto
\(\{\rho:\|\rho/\rho_*-1\|_\infty<1\}\).

Since \(\xi_{\rho_*}=0\), expanding \eqref{eq:intro-energy} with
\(H\) from \cref{sec:LET} gives
\[
 G(\phi):=\F(\rho_\phi)-\F(\rho_*)
 =\int_\Omega\rho_*H(\rho_\phi/\rho_*)\,\dd x
   +\tfrac12\int_\Omega(\Kstar\phi)W[\Kstar\phi]\,\dd x .
\]
By symmetry of \(W\), \(DG(\phi)[\eta]=\int_\Omega\xi_{\rho_\phi}\Kstar\eta\,\dd x\)
for \(\eta\in X\). The weight \(\rho_*^{-1}\) in the inner product
therefore gives \(DG(\phi)[\eta]=\ip{M(\phi)}{\eta}\) with
\begin{equation}\label{eq:gradient-identity}
 \Kstar M(\phi)=\rho_*\,\xi_{\rho_\phi},\qquad
 \xi_{\rho_\phi}=\log(\rho_\phi/\rho_*)+W[\Kstar\phi].
\end{equation}
The \(\Hstar\)-gradient \(M(\phi)\) lies in \(X\) even if
\(\xi_{\rho_\phi}\notin H^1\). For \(\|\phi\|_X\leq1/2\) we have
\begin{equation}\label{eq:reaction-comparison}
 \|M(\phi)\|_{\Hstar}^2=\int_\Omega\rho_*\,\xi_{\rho_\phi}^2\,\dd x
 \asymp\int_\Omega\rho_\phi\,\xi_{\rho_\phi}^2\,\dd x .
\end{equation}

The logarithmic series in \(L^\infty\) gives analyticity of \(G\)
and \(M\) on the open unit ball of \(X\). Differentiating
\eqref{eq:gradient-identity} at zero gives
\[
 DM(0)=I+T,\qquad \Kstar T\eta=\rho_*W[\Kstar\eta].
\]
For the kernels of \cref{thm:jko}, \(W[\cdot]\) is compact on both
\(L^2\) and \(L^\infty\) by \cref{sec:kernel}. In this case
\eqref{eq:intro-reaction-LS} also follows from Gajewski and Griepentrog
\cite[Theorem~6]{GaGr06} applied without affine constraints.
Under \eqref{eq:kernel-tail} we use compactness of \(T\) on \(\Hstar\)
and a truncation argument on \(X\).

\begin{lemma}[The linearized gradient]\label{lem:K-compact}
The operator \(DM(0)\) extends to a self-adjoint operator on \(\Hstar\)
with finite-dimensional kernel \(E\subset X\) satisfying
\(\Kstar E=\rho_*\Ker L\). It is an isomorphism on \(E^\perp\)
and on \(X\cap E^\perp\), with orthogonality in \(\Hstar\).
\end{lemma}

\begin{proof}
The formula for \(T\) extends to \(\Hstar\). Replacing \(W\) by
\(W_R=W\mathbf1_{\{|W|\leq R\}}\) defines \(T_R\). Schur's test
with measure \(\rho_*\,\dd x\) and \eqref{eq:kernel-tail} give
\[
 \|T-T_R\|_{Y\to Y}\leq\|\rho_*\|_\infty\|W-W_R\|_{\mathrm S}
 \longrightarrow0\qquad(Y=\Hstar,X).
\]
Under the isometry \(\Kstar\), \(T_R\) acts on
\(L^2(\Omega,\rho_*^{-1}\,\dd x)\) by \(g\mapsto\rho_*W_R[g]\).
Its kernel relative to this measure is
\(\rho_*(x)W_R(x,y)\rho_*(y)\), symmetric and square integrable.
Thus \(T\) is compact and self-adjoint on \(\Hstar\). Fredholm theory
gives \(\dim E<\infty\) and invertibility of \(DM(0)\) on \(E^\perp\).
Moreover, \(\Kstar DM(0)\phi=g+\rho_*W[g]\) for \(g=\Kstar\phi\),
so \(\phi\in E\) exactly when \(g/\rho_*\in\Ker L\).

Choose \(R\) so that \(\|T-T_R\|\leq1/2\) on \(\Hstar\) and \(X\).
The Neumann series for \((I+T-T_R)^{-1}\) on the two spaces agree on \(X\).
If \(\phi\in\Hstar\) and \(DM(0)\phi=\eta\in X\), then
\((I+T-T_R)\phi=\eta-T_R\phi\). By Cauchy--Schwarz,
\(\|T_R\phi\|_X=\|W_R[\Kstar\phi]\|_\infty
\leq R\,m(\rho_*)^{1/2}\|\phi\|_{\Hstar}\).
Applying the inverse on \(X\) gives \(\phi\in X\) and
\(\|\phi\|_X\leq C(\|\eta\|_X+\|\phi\|_{\Hstar})\).
Taking \(\eta=0\) gives \(E\subset X\). For \(\eta\in X\cap E^\perp\)
the solution in \(E^\perp\) satisfies \(\|\phi\|_{\Hstar}\leq C\|\eta\|_{\Hstar}\),
hence \(\|\phi\|_X\leq C'\|\eta\|_X\).
\end{proof}

\subsection{Finite-dimensional reduction}

Let \(\Pi\) be the orthogonal projection in \(\Hstar\) onto \(E\).
Since \(E\subset X\) is finite-dimensional, \(\Pi:\Hstar\to X\) is
bounded. To find a graph over \(E\) on which the gradient lies in
\(E\), we solve for each small \(k\in E\)
\[
 (I-\Pi)M(k+w)=0,\qquad w\in X\cap E^\perp .
\]
At \((0,0)\) the derivative in \(w\) is the restriction of \(DM(0)\)
to \(X\cap E^\perp\), an isomorphism by \cref{lem:K-compact}.
The analytic implicit function theorem gives a unique small solution
\(w(k)\) with \(w(0)=0\). Differentiation gives \(Dw(0)=0\) since
\(DM(0)\) vanishes on \(E\). Thus
\begin{equation}\label{eq:reduced-manifold}
 \Xi(k):=k+w(k),\qquad \Pi\Xi(k)=k,\qquad M(\Xi(k))\in E .
\end{equation}
Set \(\Gamma(k)=G(\Xi(k))\) and equip \(E\) with the inner product
\(\ip{\cdot}{\cdot}\). For \(\ell\in E\) the term \(Dw(k)\ell\) lies in \(E^\perp\),
so the chain rule gives
\begin{equation}\label{eq:M-reduced}
 D\Gamma(k)[\ell]=\ip{M(\Xi(k))}{\ell},\qquad
 \nabla\Gamma(k)=M(\Xi(k)).
\end{equation}
In particular \(D^2\Gamma(0)=0\), since \(D\Xi(0)\ell=\ell\in E\).

\begin{proposition}[Gradient exponents]\label{prop:pullback-LS}
For \(\theta\in[1/2,1)\), the local inequalities
\[
 \begin{aligned}
 |\Gamma(k)|^\theta&\leq C\|\nabla\Gamma(k)\|_{\Hstar}
    &&\text{for small }k\in E,\\
 |G(\phi)|^\theta&\leq C'\|M(\phi)\|_{\Hstar}
    &&\text{for small }\phi\in X
 \end{aligned}
\]
are equivalent. They hold for \(\theta=1/2\) exactly when \(\Gamma\)
vanishes identically near zero.
\end{proposition}

\begin{proof}
Restriction to \(\phi=\Xi(k)\) gives the inequality for \(\Gamma\)
by \eqref{eq:M-reduced}. Conversely, for \(\phi\) small in \(X\),
put \(\widehat\phi=\Xi(\Pi\phi)\). By \eqref{eq:reduced-manifold},
\(h:=\phi-\widehat\phi\in E^\perp\) and \(M(\widehat\phi)\in E\).

To estimate \(h\), differentiate \eqref{eq:gradient-identity} to obtain
\[
 \Kstar\bigl(DM(\psi)-DM(0)\bigr)\eta
 =\left(\frac{\rho_*}{\rho_\psi}-1\right)\Kstar\eta .
\]
For \(\|\psi\|_X\leq\delta<1/2\) the multiplier is bounded by
\(2\delta\), so \(\|(DM(\psi)-DM(0))\eta\|_{\Hstar}\leq2\delta\|\eta\|_{\Hstar}\).
For \(\phi\) sufficiently small, the segment from \(\widehat\phi\) to
\(\phi\) lies in this ball. Integrating along it and projecting onto
\(E^\perp\), we obtain by \cref{lem:K-compact}
\[
 \|h\|_{\Hstar}\leq C\|DM(0)h\|_{\Hstar}
 \leq C\bigl(\|(I-\Pi)M(\phi)\|_{\Hstar}+2\delta\|h\|_{\Hstar}\bigr).
\]
Choosing \(2C\delta<1/2\) gives \(\|h\|_{\Hstar}\leq 2C\|M(\phi)\|_{\Hstar}\).

Moreover \(DG(\widehat\phi)[h]=\ip{M(\widehat\phi)}{h}=0\).
Since \(M\) is Lipschitz with respect to \(\|\cdot\|_{\Hstar}\) on this ball, integration
along the same segment and \eqref{eq:M-reduced} give
\[
 |G(\phi)-\Gamma(\Pi\phi)|\leq C\|h\|_{\Hstar}^2,\qquad
 \|\nabla\Gamma(\Pi\phi)\|_{\Hstar}=\|M(\widehat\phi)\|_{\Hstar}\leq C'\|M(\phi)\|_{\Hstar}.
\]
Applying the reduced inequality at \(\Pi\phi\) and using
\(2\theta\geq1\) and \(M(\phi)\to0\), we obtain
\[
 |G(\phi)|^\theta\leq C\bigl(\|\nabla\Gamma(\Pi\phi)\|_{\Hstar}+\|M(\phi)\|_{\Hstar}^{2\theta}\bigr)
 \leq C'\|M(\phi)\|_{\Hstar}.
\]

It remains to characterize the exponent \(1/2\). The reduced
energy, its gradient and its Hessian all vanish at zero. If
\(\Gamma\) is not identically zero near zero, analyticity gives a
first nonzero homogeneous term of degree \(d\geq3\). Along a ray
\(k=t\ell\) on which this term is nonzero,
\[
 |\Gamma(t\ell)|^{1/2}\asymp |t|^{d/2},\qquad
 \|\nabla\Gamma(t\ell)\|_{\Hstar}=O(|t|^{d-1}).
\]
Since \(d/2<d-1\), the gradient inequality fails for \(\theta=1/2\).
If \(\Gamma\) vanishes identically, the inequality is immediate.
For the converse in a more general analytic setting, see~\cite{Feehan20}.
\end{proof}

\begin{proof}[Proof of \cref{thm:intro-local}]
The finite-dimensional \L{}ojasiewicz inequality
\cite{Lojasiewicz65,Lojasiewicz84} gives an exponent
\(\theta\in[1/2,1)\) for \(\Gamma\). By \cref{prop:pullback-LS}
the same exponent works for \(G\). The norm comparison
\eqref{eq:reaction-comparison} gives \eqref{eq:intro-reaction-LS}.
Adding the nonnegative transport term gives \eqref{eq:intro-HK-LS}.

\emph{The Morse--Bott condition.}
The affine chart identifies the nearby stationary densities with the
zeros of \(M\). By \eqref{eq:reduced-manifold} and \eqref{eq:M-reduced}
these zeros are precisely the points \(\Xi(k)\) with
\(\nabla\Gamma(k)=0\). If \(\Gamma\) vanishes near zero, the
reduced manifold consists of zeros of \(M\) and has dimension
\(\dim E=\dim\Ker L\). Conversely, if \(S\) is a \(C^1\) manifold of
zeros through zero of this dimension, differentiating \(M|_S=0\)
gives \(T_0S\subset E\), with equality by dimension. Thus
\(\Pi|_S\) is a local diffeomorphism at zero and \(\nabla\Gamma=0\)
near zero in \(E\). Hence \(\Gamma=0\) there since \(\Gamma(0)=0\).
The claim follows from \cref{prop:pullback-LS}.

\emph{The full dissipation.}
Assume \(\Ker L\subset H^1\). For \(\rho=\rho_{\Xi(k)}\),
\eqref{eq:gradient-identity}, \eqref{eq:M-reduced} and
\cref{lem:K-compact} give
\[
 \rho_*\xi_\rho=\Kstar\nabla\Gamma(k)\in\Kstar E=\rho_*\Ker L .
\]
On \(\Ker L\) the \(L^2\) norm controls the \(H^1\) norm by finite
dimensionality. Thus the density bounds and \eqref{eq:reaction-comparison}
give
\[
 \sqrt{\Diss(\rho)}\leq C\|\xi_\rho\|_{H^1}
 \leq C'\|M(\Xi(k))\|_{\Hstar}=C'\|\nabla\Gamma(k)\|_{\Hstar} .
\]
Since \(\F(\rho)-\F(\rho_*)=\Gamma(k)\), every exponent in
\eqref{eq:intro-HK-LS} works for \(\Gamma\), hence for
\eqref{eq:intro-reaction-LS} by \cref{prop:pullback-LS} and
\eqref{eq:reaction-comparison}.

For the kernels of \cref{thm:jko}, every \(f\in\Ker L\) satisfies
\(f=-W[\rho_*f]\). With \(q=2\) and \(Y=0\), \eqref{eq:kernel-flux}
gives \(\|W[g]\|_{H^1}\leq C\|g\|_2\). Applying this estimate to
\(g=\rho_*f\in L^2\) proves that \(\Ker L\subset H^1\).
\end{proof}

\subsection{Convergence on precompact orbits}\label{sec:convergence}

\begin{theorem}[Convergence and rates]\label{thm:precompact}
Let \(V\in L^\infty(\Omega)\) and let \(W\) be a measurable symmetric
kernel satisfying \eqref{eq:kernel-tail}. Suppose that
\(t\mapsto\rho(t)\), \(t\geq t_0>0\), is continuous in \(L^\infty\)
and locally absolutely continuous in \(\HK\). Suppose the densities
have common positive lower and upper bounds and form a precompact
subset of \(L^\infty\). Assume that the energy is locally absolutely
continuous and that for almost every \(t\geq t_0\),
\[
 -\frac{\dd}{\dd t}\F(\rho(t))=\Diss(\rho(t)),\qquad
 |\dot\rho(t)|_{\HK}\leq\sqrt{\Diss(\rho(t))}.
\]
Then there is a positive density \(\rho_*\) with \(\xi_{\rho_*}=0\)
such that
\[
 \int_{t_0}^\infty\sqrt{\Diss(\rho(t))}\,\dd t<\infty,\qquad
 \rho(t)\longrightarrow\rho_*\quad\text{in }L^\infty\text{ and in }\HK .
\]
For each \(\theta\) admissible in \eqref{eq:intro-reaction-LS} at
\(\rho_*\), there are \(C,c>0\) such that for large \(t\),
\begin{equation}\label{eq:intro-rate}
  \HK(\rho(t),\rho_*)\leq
  \begin{cases}
    Ce^{-ct}, & \theta=1/2,\\
    C(1+t)^{-(1-\theta)/(2\theta-1)}, & \theta>1/2.
  \end{cases}
\end{equation}
\end{theorem}

\begin{proof}
\emph{A stationary accumulation point.}
Let \(\mathscr C\) be the \(L^\infty\)-closure of the orbit.
The energy is continuous on this compact set, so the energy identity
gives \(\int_{t_0}^\infty\Diss(\rho(t))\,\dd t<\infty\).
Choose times \(t_j\to\infty\) with \(\Diss(\rho(t_j))\to0\).
By compactness we may assume \(\rho(t_j)\to\rho_*\) in \(L^\infty\).
The common lower bound \(\underline\rho>0\) gives
\(\|\xi_{\rho(t_j)}\|_2^2\leq\underline\rho^{-1}\Diss(\rho(t_j))\to0\).
Schur's test gives
\[
 \|\xi_{\rho(t_j)}-\xi_{\rho_*}\|_\infty
 \leq\bigl(\underline\rho^{-1}+\|W\|_{\mathrm S}\bigr)
       \|\rho(t_j)-\rho_*\|_\infty\longrightarrow0 .
\]
Hence \(\xi_{\rho_*}=0\). The energy gap
\(z(t)=\F(\rho(t))-\F(\rho_*)\) decreases to zero. If it reaches
zero in finite time, the energy identity and the speed bound make
the trajectory constant thereafter. We may thus assume \(z>0\).

\emph{A local length bound.}
By \cref{thm:intro-local}\textup{(i)} we can fix an exponent \(\theta\) admissible
in \eqref{eq:intro-reaction-LS} at \(\rho_*\).
On any interval \([s,t]\) where \(\rho\) stays in the corresponding
\(L^\infty\)-neighborhood \(U\), for a.e. \(r\in[s,t]\) we have
\[
 -\frac{\dd}{\dd r}z(r)^{1-\theta}
  =(1-\theta)\frac{\Diss(\rho(r))}{z(r)^\theta}
  \geq c(1-\theta)\sqrt{\Diss(\rho(r))}.
\]
Integrating and dropping the nonnegative term \(z(t)^{1-\theta}\) yields
\begin{equation}\label{eq:length-bound}
  \int_s^t\sqrt{\Diss(\rho(r))}\,\dd r
  \leq\frac{z(s)^{1-\theta}}{c(1-\theta)}.
\end{equation}

\emph{Staying in the neighborhood.}
Since \(\HK\) metrizes narrow convergence, the identity map from
\(\mathscr C\) with its \(L^\infty\) topology to \(\mathscr C\) with
its \(\HK\) topology is continuous. By compactness it is a
homeomorphism. Choose \(\delta>0\) so
that the closed \(\HK\)-ball of radius \(\delta\) about \(\rho_*\)
in \(\mathscr C\) lies in \(U\). For large \(j\), a first time
\(t>t_j\) at distance \(\delta\) would contradict the speed bound and
\eqref{eq:length-bound}, since
\[
 \delta=\HK(\rho(t),\rho_*)\leq\HK(\rho(t_j),\rho_*)+
       \frac{z(t_j)^{1-\theta}}{c(1-\theta)}<\delta .
\]
Thus \eqref{eq:length-bound} holds on the entire tail. On earlier
compact intervals \(\sqrt{\Diss(\rho)}\) is integrable by
Cauchy--Schwarz. The trajectory has finite length and converges to
its subsequential limit in \(\HK\), hence uniformly.

\emph{Decay rates.}
On the tail, \(z'\leq-c^2z^{2\theta}\). Integrating gives
\[
 z(t)\leq
 \begin{cases}
 Ce^{-c^2t}, & \theta=1/2,\\
 C(1+t)^{-1/(2\theta-1)}, & \theta>1/2 .
 \end{cases}
\]
Letting the upper endpoint in \eqref{eq:length-bound} tend to infinity
and using the speed bound, we obtain
\(\HK(\rho(t),\rho_*)\leq z(t)^{1-\theta}/[c(1-\theta)]\).
The bounds on \(z(t)\) now give \eqref{eq:intro-rate}.
\end{proof}

\begin{proof}[Proof of \cref{thm:intro-main}\textup{(ii)}]
Fix \(t_0>0\). The density bounds and precompactness on \([t_0,\infty)\)
follow from \cref{prop:mass-energy-alternative,cor:mass-compactness}.
The kernel satisfies \eqref{eq:kernel-tail} by \cref{sec:kernel}.
Classical regularity, \eqref{eq:trace-laws} and \eqref{eq:exact-speed}
give the required continuity, energy identity and speed bound.
By \cref{thm:precompact}, the trajectory has finite \(\HK\)-length
on \([t_0,\infty)\) and converges in \(\HK\) and uniformly to a
density satisfying \(\rho_*=e^{-V-W[\rho_*]}\).
On \([0,t_0]\), \eqref{eq:metric-ede} and \eqref{eq:exact-speed}
bound the length by \(\sqrt{t_0(\F(\rho_0)-\F(\rho(t_0)))}\).

\emph{Convergence in \(C^{2,\alpha}\).}
Since \(W\) maps bounded densities into \(C^1\), the stationary
equation gives \(\rho_*\in C^1\), hence \(\rho_*\in C^{2,\alpha}\)
by elliptic Schauder regularity. Compact embedding upgrades uniform
convergence to convergence in \(C^{2,\beta}\) for every \(0<\beta<\alpha\).
To recover the endpoint exponent we return to the variable
\(v=e^P\rho\) from \eqref{eq:linearized-PDE}. Here \(P=V+W[\rho]\),
\(P_*=V+W[\rho_*]\) and \(e^{P_*}\rho_*=1\). A Schauder estimate
for \(v-1\) with homogeneous Neumann data will give
\begin{equation}\label{eq:endpoint-convergence}
  \|\rho(T)-\rho_*\|_{C^{2,\alpha}}
  \leq C\sup_{t\in[T-1,T]}\|\rho(t)-\rho_*\|_{C^2}.
\end{equation}
For large \(T\), write
\[
 I_T=[T-1,T],\quad Q_T=\Ocl\times I_T,\qquad
 \varepsilon_T=\sup_{t\in I_T}\|\rho(t)-\rho_*\|_{C^2}\longrightarrow0 .
\]
Elliptic Schauder estimates on the Green part of \(W\) give
\(\sup_{I_T}\|P-P_*\|_{C^{2,\alpha}}\leq C\varepsilon_T\).
Subtracting the stationary equation from
\[
 \rho_t=\Delta\rho+\nabla\rho\cdot\nabla P
               +\rho\Delta P-\rho(\log\rho+P)
\]
therefore yields \(\sup_{I_T}\|\rho_t\|_\infty\leq C\varepsilon_T\).

The Schauder estimate for \eqref{eq:linearized-PDE} also requires
\(P_t\) to be \(O(\varepsilon_T)\) in \(C^{\alpha,\alpha/2}(Q_T)\).
To bound \(P_t\) and its time increments in terms of \(C^1\)
differences of densities, set
\[
 \begin{aligned}
 P_f&=V+W[f], &F_f&=\nabla f+f\nabla P_f,\\
 B_f&=f(\log f+P_f), &A(f)&=W[\diver F_f-B_f].
 \end{aligned}
\]
Then \(P_t=A(\rho)\) by \eqref{eq:potential-time} and \(A(\rho_*)=0\).
For profiles \(f,g\) on the trajectory at large times or at equilibrium,
the flux difference \(F_f-F_g\) has zero normal component. Since
the densities stay in a common positive range and \(W:L^\infty\to C^1\)
is bounded, \eqref{eq:kernel-flux} and \(W^{1,q}\subset C^\alpha\)
for large \(q\) yield
\[
 \|A(f)-A(g)\|_{C^\alpha}
 \leq C\bigl(\|F_f-F_g\|_\infty+\|B_f-B_g\|_\infty\bigr)
 \leq C'\|f-g\|_{C^1}.
\]
For \(s,t\in I_T\), interpolation gives
\[
 \|\rho(t)-\rho(s)\|_{C^1}
 \leq C\|\rho(t)-\rho(s)\|_\infty^{1/2}
        \|\rho(t)-\rho(s)\|_{C^2}^{1/2}
 \leq C'\varepsilon_T|t-s|^{1/2}.
\]
Applying the estimate for \(A\) with \(f=\rho(t)\) and
\(g=\rho_*\) or \(\rho(s)\) gives
\[
 \sup_{I_T}\|P_t\|_{C^\alpha}\leq C\varepsilon_T,\qquad
 \|P_t(t)-P_t(s)\|_{C^\alpha}\leq C\varepsilon_T|t-s|^{1/2}.
\]
Thus \(P_t\) is \(O(\varepsilon_T)\) in \(C^{\alpha,\alpha/2}(Q_T)\).
So is \(v-1\), since \(\sup_{I_T}\|v-1\|_{C^1}\leq C\varepsilon_T\)
and \(v_t=e^P(\rho_t+\rho P_t)\) is \(O(\varepsilon_T)\) in \(L^\infty(Q_T)\).
Translate a fixed time cutoff \(\vartheta\) so that it is zero near
\(T-1\) and one near \(T\). By \eqref{eq:linearized-PDE}, the function
\(w=\vartheta(v-1)\) has homogeneous Neumann data, zero initial
data and satisfies
\[
 w_t-\Delta w+\nabla P\cdot\nabla w
   =\vartheta(P_tv-v\log v)+\vartheta'(v-1).
\]
The right side is \(O(\varepsilon_T)\) in \(C^{\alpha,\alpha/2}(Q_T)\)
since \(v\) stays close to \(1\). The drift \(\nabla P\) is uniformly
bounded in the same space by the kernel estimate and the bound on
\(\rho_t\). As in \cref{lem:Holder}, the Schauder estimate gives
\(\|v(T)-1\|_{C^{2,\alpha}}=\|w(T)\|_{C^{2,\alpha}}\leq C\varepsilon_T\).
Now \(\rho(T)=e^{-P(T)}v(T)\) and the bound on \(P(T)-P_*\)
give \eqref{eq:endpoint-convergence}.
\end{proof}

\begin{remark}[Rates in H\"older norms]
For a global solution in \cref{thm:intro-main}, let \(\theta\) be
admissible in \eqref{eq:intro-reaction-LS} at its limit \(\rho_*\).
Convergence in \(C^{2,\alpha}\) is exponential for \(\theta=1/2\).
For \(\theta>1/2\),
\[
 \|\rho(t)-\rho_*\|_{C^{2,\alpha}}
 =O\bigl((1+t)^{-\eta(1-\theta)/(2\theta-1)}\bigr),\qquad
 \eta=\frac{2\alpha}{(n+4)(2+\alpha)} .
\]

Write \(f(t)=\rho(t)-\rho_*\) and \(z(t)=\F(\rho(t))-\F(\rho_*)\).
The weak no-flux equation and density bound give
\(\|\partial_t\rho\|_{(H^1)'}\leq C\sqrt{\Diss(\rho)}\).
Integrating to infinity and using \eqref{eq:length-bound} yields
\(\|f(t)\|_{(H^1)'}\leq C'z(t)^{1-\theta}\) for large \(t\).

Suppose \(\delta=\|f(t)\|_\infty>0\). By the uniform Lipschitz bound,
\(f(t)\) has fixed sign and magnitude at least \(\delta/2\) in a ball
of radius \(r=c_0\delta\) about a point where \(|f(t)|=\delta\).
Take a smooth nonnegative cutoff in that ball, equal to one on the
concentric ball of half the radius, and restrict it to \(\Omega\).
Its \(H^1\) norm is at most \(Cr^{n/2-1}\). The smooth-domain volume
bound and duality now give
\[
 c\delta r^n\leq C r^{n/2-1}\|f(t)\|_{(H^1)'},\qquad
 \delta\leq C'\|f(t)\|_{(H^1)'}^{2/(n+4)} .
\]
Interpolating with the uniform \(C^{2,\alpha}\) bound gives
\[
 \|f(t)\|_{C^2}\leq C \delta^{\alpha/(2+\alpha)}
                 \leq C' z(t)^{\eta(1-\theta)}.
\]
By \eqref{eq:endpoint-convergence} and monotonicity of \(z\),
\[
 \|f(t)\|_{C^{2,\alpha}}
 \leq C\sup_{s\in[t-1,t]}\|f(s)\|_{C^2}
 \leq C z(t-1)^{\eta(1-\theta)}
\]
for large \(t\). The decay of \(z\) gives the stated rates.
\end{remark}

\begin{remark}[Smooth coefficients]\label{rem:smooth-coefficients}
For smooth \(V,W_{\mathrm r}\), uniform positivity lets us iterate
the Neumann estimates for \eqref{eq:linearized-PDE} on positive-time
tails. In \eqref{eq:potential-time} spatial derivatives fall on
\(W_{\mathrm r}\) in the regular part, while the Green operator gains
one derivative on the flux and two on the source. Time derivatives
use the preceding step. The resulting \(C^{j+1}\) bounds give
precompactness in each \(C^j\), hence convergence in \(C^\infty(\Ocl)\).
\end{remark}

\subsection{Sharpness at the blow-up threshold}\label{sec:sharp-rate}

In the opening example with \(V=0\), the two stationary masses
coalesce at \(m=e|\Omega|\) when \(a|\Omega|=e^{-1}\).
For general \(V\), the corresponding critical kernel is \(W\equiv-1/M_V\).
For this constant kernel, the sharp mass barrier in
\cref{prop:mass-barrier} is \(M_V\). Thus every admissible initial
density of mass at most \(M_V\) generates a global solution, which
converges to \(\sigma_V\) by the following proposition.

\begin{proposition}[Optimal exponent and exact convergence rate]\label{prop:sharp-rate}
In the setting of \cref{thm:jko}, a positive equilibrium of energy
\(B_V\) exists if and only if \(W[\sigma_V]\equiv-1\), where
\(\sigma_V=e^{1-V}\). Suppose this condition holds. Then \(\sigma_V\) is the unique
positive equilibrium and its optimal exponent in both inequalities
of \cref{thm:intro-local} is \(2/3\). Every global solution of
\cref{thm:jko} satisfies \(\HK(\rho(t),\sigma_V)=O(t^{-1})\) as \(t\to\infty\).
For initial data
\(\rho_0=e^{s_0}\sigma_V\), the solution blows up in finite time
if \(s_0>0\). If \(s_0<0\), the solution is global and
\[
 \HK(\rho(t),\sigma_V)\sim\frac{2\sqrt{M_V}}{t}
 \qquad(t\to\infty).
\]
\end{proposition}

\begin{proof}
At a positive equilibrium \(\rho\), the mass balance gives
\(\F(\rho)=J(\rho)\). By \cref{lem:mass-energy}, this value equals
\(B_V\) if and only if \(\rho=\sigma_V\). The equivalence follows
from \(\xi_{\sigma_V}=1+W[\sigma_V]\).

Assume \(W[\sigma_V]\equiv-1\). For any density \(\rho=(1+h)\sigma_V\)
with \(\rho,\rho^{-1}\in L^\infty\), symmetry of \(W\) gives
\[
 -\int_\Omega\sigma_V\xi_\rho\,\dd x
 =-\int_\Omega\sigma_V\bigl(\log(1+h)+W[\sigma_V h]\bigr)\,\dd x
 =\int_\Omega\sigma_V\bigl(h-\log(1+h)\bigr)\,\dd x\geq0 .
\]
Equality holds only for \(h=0\) a.e., so \(\sigma_V\) is the unique positive equilibrium.

Set \(\rho_*=\sigma_V\). Since \(1\in\Ker L\) and
\(\Kstar 1=\sigma_V\), we have \(1\in E\) by \cref{lem:K-compact}.
For small \(k\in E\), set \(\rho=\rho_{\Xi(k)}\) and
\(h=\Kstar\Xi(k)/\sigma_V\). As \(\|h\|_\infty\) is small,
\(h-\log(1+h)\geq c h^2\). By \eqref{eq:gradient-identity} and
\eqref{eq:M-reduced},
\[
 \begin{aligned}
 \sqrt{M_V}\,\|\nabla\Gamma(k)\|_{\Hstar}
 &\geq -D\Gamma(k)[1]=-\int_\Omega\sigma_V\xi_\rho\,\dd x\\
 &\geq c\int_\Omega\sigma_V h^2\,\dd x
 =c\|\Xi(k)\|_{\Hstar}^2\geq c\|k\|_{\Hstar}^2 ,
 \end{aligned}
\]
where \(\|1\|_{\Hstar}^2=M_V\) and \(\Pi\Xi(k)=k\).
Since \(\Gamma(0)=D\Gamma(0)=D^2\Gamma(0)=0\),
\(|\Gamma(k)|\leq C\|k\|_{\Hstar}^3\). Hence
\(|\Gamma(k)|^{2/3}\leq C'\|\nabla\Gamma(k)\|_{\Hstar}\).
By \cref{prop:pullback-LS} and \eqref{eq:reaction-comparison},
\(2/3\) is admissible in \eqref{eq:intro-reaction-LS} and thus also
in \eqref{eq:intro-HK-LS}.
By \cref{thm:intro-main}\textup{(ii)} every global solution converges
to \(\sigma_V\), and \cref{thm:precompact} gives the rate with \(\theta=2/3\).

On the ray \(\rho=e^s\sigma_V\), the identity
\(W[\rho]=-e^s\) gives \(\xi_\rho=1+s-e^s\), constant in space.
Thus the ray is invariant and
\[
 s'=e^s-1-s,\qquad
 \F(e^s\sigma_V)-B_V
   =M_V\left(se^s-\tfrac12(e^{2s}-1)\right)
   =-\tfrac{M_V}{6}s^3+O(s^4).
\]
The derivative of the energy with respect to \(s\) is
\(M_Ve^s(1+s-e^s)<0\) for \(s\ne0\). Thus \(s_0>0\) gives
finite-time blow-up by \cref{thm:intro-main}. If \(s_0<0\), then
\(s(t)\uparrow0\) and \((-1/s)'=s'/s^2\to1/2\). Thus \(s(t)\sim-2/t\),
and the cone law \eqref{eq:cone} gives
\[
 \HK(\rho(t),\sigma_V)=2\sqrt{M_V}\bigl(1-e^{s(t)/2}\bigr)
                \sim \frac{2\sqrt{M_V}}{t}.
\]

Finally, the reaction and full dissipations coincide on this ray, with
\[
 \sqrt{\Diss(e^s\sigma_V)}
 =\sqrt{M_V e^s}\,|1+s-e^s|\sim\tfrac12\sqrt{M_V}\,s^2
 \qquad(s\to0).
\]
Since the energy gap has order \(|s|^3\), either gradient inequality
requires \(3\theta\geq2\). This proves optimality.
\end{proof}

\section*{Acknowledgment}
This research was supported by the National Research Foundation of Korea
(NRF) under grant No.~\mbox{RS-2023-00219980}.

\section*{AI statement} 
The author used GPT-6 and Claude Opus 5.6 to revise the exposition
and mathematical arguments, particularly in the analysis of mass blow-up.
The author has verified the material and takes
full responsibility for the content.

\renewcommand{\bibliofont}{\small}
\AddToHook{cmd/thebibliography/after}{\setlength{\itemsep}{1.5pt plus 0.5pt minus 0.5pt}}
\urlstyle{same}
\bibliographystyle{plain}
\bibliography{references}

\end{document}